\documentclass[12pt,a4paper]{article}

\usepackage[utf8]{inputenc}
\usepackage[T1]{fontenc}
\usepackage[english]{babel}
\usepackage{amsmath,amssymb,amsthm,amsfonts}
\usepackage{mathrsfs}
\usepackage{geometry}
\usepackage{enumitem}
\usepackage{hyperref}
\usepackage{cleveref}
\usepackage{bm}
\usepackage{booktabs}
\usepackage{array}
\usepackage{xcolor}

\theoremstyle{plain}
\newtheorem{theorem}{Theorem}[section]
\newtheorem{lemma}[theorem]{Lemma}
\newtheorem{proposition}[theorem]{Proposition}
\newtheorem{corollary}[theorem]{Corollary}

\theoremstyle{definition}
\newtheorem{definition}[theorem]{Definition}
\newtheorem{example}[theorem]{Example}
\newtheorem{problem}[theorem]{Open Problem}

\theoremstyle{remark}
\newtheorem{remark}[theorem]{Remark}

\newcommand{\HH}{\mathbb{H}}
\newcommand{\CC}{\mathbb{C}}
\newcommand{\RR}{\mathbb{R}}
\newcommand{\SSS}{\mathbb{S}}

\newcommand{\DD}{\mathbb{D}}
\newcommand{\cI}{\mathcal{I}}
\newcommand{\cO}{\mathcal{O}}
\newcommand{\cS}{\mathcal{S}}
\newcommand{\cM}{\mathcal{M}}
\newcommand{\cF}{\mathcal{F}}
\newcommand{\cJ}{\mathcal{J}}
\newcommand{\cK}{\mathcal{K}}

\newcommand{\cB}{\mathcal{B}}

\newcommand{\cN}{\mathcal{N}}
\newcommand{\cP}{\mathcal{P}}

\DeclareMathOperator{\Ree}{Re}
\DeclareMathOperator{\Imm}{Im}
\DeclareMathOperator{\hull}{hull}
\DeclareMathOperator{\SR}{SR}
\DeclareMathOperator{\SRGS}{SR_{GS}}
\DeclareMathOperator{\SRsl}{SR_{sl}}
\DeclareMathOperator{\SRI}{SR_I}
\DeclareMathOperator{\SRs}{SR_s}
\DeclareMathOperator{\Hol}{Hol}
\DeclareMathOperator{\dimH}{dim_H}
\DeclareMathOperator{\dist}{dist}

\DeclareMathOperator{\intt}{int}
\newcommand{\norm}[1]{\left\lVert #1 \right\rVert}
\newcommand{\abs}[1]{\left\lvert #1 \right\rvert}
\newcommand{\conj}[1]{\overline{#1}}
\newcommand{\sphere}[1]{[#1]}
\newcommand{\unf}[1]{\widetilde{#1}}
\newcommand{\axhull}[1]{\widehat{#1}}

\newcommand{\st}{\,:\,}

\newcommand{\eps}{\varepsilon}
\newcommand{\del}{\partial}

\newcommand{\impl}{\Longrightarrow}

\newcommand{\restr}[1]{\big|_{#1}}
\newcommand{\Loc}{\mathrm{loc}}

\title{\textbf{Normal Families and Omitted Values\\
for Slice Regular Functions of a Quaternionic Variable}}

\author{Fethi Neji\\[4pt]
\small Higher Institute of Informatics of Medenine,\\
\small University of Gabes,\\
\small Laboratory of Mathematics and Applications, Tunisia\\[2pt]
\small \texttt{fethi.neji@isim.rnu.tn}}

\date{November 2026}

\begin{document}
\maketitle

\begin{abstract}
We study normal families of slice regular functions of a quaternionic variable and the role played by omitted values. Using the Ghiloni--Perotti stem-function formalism we first record, with short proofs, a quaternionic Montel theorem, the Montel property of the space of slice regular functions, and Vitali, Osgood-type and Hurwitz theorems. For functions preserving one slice we prove a Montel criterion, a Picard-type theorem and a transfer principle for arbitrary one-variable normality criteria. For general slice regular functions we show that a Montel-type criterion with finitely many omitted points fails for at most three points and for four affinely dependent points, and that such a criterion for four affinely independent points would imply the four-point Picard theorem of Ren and Zhao. Our main new result is a Schottky-type bound and a Montel criterion for families omitting an open ball, or more generally a closed set separating $\mathbb{H}$; in particular, an entire slice regular function omitting an open ball is constant. We then show what fails without axial symmetry and prove a Montel and a Vitali theorem on ``fans'' in the slice topology, in which boundedness on two slices suffices. A short final section treats the dynamics of slice preserving maps (Fatou and Julia sets as circular hulls, the quaternionic Mandelbrot set).
\end{abstract}

\tableofcontents

\section{Introduction}\label{sec:intro}

Slice regular functions, introduced by Gentili and Struppa~\cite{GentiliStruppa2007}, form the most successful quaternionic analogue of holomorphic functions: they contain all convergent power series $\sum q^n a_n$, admit a Cauchy formula, an identity principle and a Representation Formula, and have a rich zero theory~\cite{GSS2013}. The monograph~\cite{GSS2013} (second edition~\cite{GSS2022}) is the standard reference. Ghiloni and Perotti~\cite{GhiloniPerotti2011} reformulated the theory through \emph{stem functions}, which are holomorphic maps from a planar domain into the complexification $\CC\otimes\HH \cong \CC^4$ satisfying a reality condition.

\medskip

\noindent\textbf{Relation to the literature.}
The value-distribution theory of slice regular functions has been developed recently from the stem-function point of view. Bisi and Winkelmann~\cite{BW2020} show that an entire slice regular function omitting five quaternionic values not contained in a proper real affine $3$-subspace is constant, that every triple of quaternions is the omitted set of a non-constant entire slice regular function, and that $f(\HH) = \HH \setminus \CC_I$ is possible; Ren and Zhao~\cite{RZ2026} extend the constancy statement to four affinely independent omitted values. In particular, the quaternionic Picard problem is, for entire functions, essentially settled by Nevanlinna-type methods, and our Picard-type statement (Theorem~\ref{thm:picardslice}) is only the elementary slice-preserving case; the new point here is the \emph{normal family} formulation, i.e.\ Theorem~\ref{thm:transfer}, which transfers arbitrary one-variable normality criteria. For dynamics, Bisi and De Martino~\cite{BDM2020} study real-coefficient (slice preserving) polynomials and describe their filled Julia set slice by slice as a circular set, together with equilibrium measures; our Proposition~\ref{prop:fatoujulia} gives the corresponding statement for Fatou \emph{and} Julia sets in terms of normality, and for general slice preserving maps. The ``Julia theory'' of Ren and Wang~\cite{RW2015} concerns the boundary behaviour of self-maps of the ball, not dynamical Julia sets. A Montel theorem for slice regular functions on the unit ball is proved by Sarfatti~\cite[Thm.~4.4]{Sarfatti2015}; Theorem~\ref{thm:montel} extends it to arbitrary axially symmetric open sets, with its converse and the Montel property of $\SR(\Omega)$. We have not found in the literature explicit statements of the Vitali/Osgood-type convergence theorems or of the Hurwitz/Rouch\'e theorems of \S\ref{sec:zeros}, but we do not claim that no such statement exists. For omitted values, the Schottky-type bound and Montel criterion for families omitting a ball (Theorem~\ref{thm:ball}) follow from the Montel and Hurwitz theorems of the present paper applied to the stem function of the regular reciprocal.

\medskip

\noindent\textbf{Scope.}
Apart from \S\ref{sec:nonaxial}, we work on axially symmetric open sets $\Omega \subset \HH$, where the stem-function formalism gives a complete description of $\SR(\Omega)$. Extensions of slice regularity to non-axially-symmetric domains are due to Dou, Ren and Sabadini~\cite{DRS2023} (see also~\cite{DRS2021}) and, for domains without real points, to Altavilla~\cite{Altavilla2015}; \S\ref{sec:nonaxial} shows what survives of our theory there.

\medskip

\noindent\textbf{Point of view.}
The Ghiloni--Perotti reformulation identifies the topological vector space $\SR(\Omega)$ with a closed subspace of $\cO(\unf{\Omega}; \CC^4)$. Every compactness statement on an axially symmetric set is then a statement about vector-valued holomorphic functions of one complex variable, plus a bookkeeping of norms (Lemma~\ref{lem:normcompare}). This gives short rigorous proofs and shows where the quaternionic situation is genuinely different from the complex one.

\medskip

\noindent\textbf{Main results.}
The central question is: \emph{which omitted-value conditions force a family of slice regular functions to be normal?}
\begin{enumerate}[label=(\Alph*),leftmargin=*]
\item \emph{Functions preserving a slice} (\S\ref{sec:slice}). Normality of $\cF$ is equivalent to normality of its restriction to one slice (Theorem~\ref{thm:transfer}); hence Montel's and Picard's criteria transfer (Theorems~\ref{thm:montelslice}, \ref{thm:picardslice}).
\item \emph{General functions: obstructions.} A Montel-type criterion for a finite set $A$ of omitted points fails if $\#A \leq 3$ or if $\#A = 4$ and $A$ is affinely dependent; for $\#A = 4$ affinely independent it would imply the Ren--Zhao four-point Picard theorem~\cite{RZ2026} (Proposition~\ref{prop:omittednec}, Open Problems~\ref{prob:picard}, \ref{prob:intermediate}).
\item \emph{General functions: a positive result} (Theorem~\ref{thm:ball}, Corollary~\ref{cor:separating}). For $f \in \SR(\Omega)$ omitting an open ball $B(a,r)$, a Schottky-type bound holds and the family of all such $f$ is normal in the extended sense. Hence an entire slice regular function omitting a ball is constant, and the same normality holds for families omitting a closed set that disconnects $\HH$. The proof applies Montel and Hurwitz (Theorem~\ref{thm:hurwitz}) to the stem function of the regular reciprocal $(f-a)^{-*}$.
\item \emph{Without axial symmetry} (\S\ref{sec:nonaxial}). Montel's theorem fails (Example~\ref{ex:nonaxial}), but holds on ``fans'' in the slice topology of~\cite{DRS2023}, and boundedness on only two slices suffices (Theorem~\ref{thm:montelfan}, Corollary~\ref{cor:vitalifan}).
\end{enumerate}
The tools used are collected in \S\ref{sec:prelim}--\S\ref{sec:zeros}: the stem isomorphism and the Montel theorem (Theorem~\ref{thm:montel}), the Montel property and compact restriction maps, the coefficient criterion (Theorem~\ref{thm:coeff}), Vitali and Osgood-type theorems with the exceptional set identified as the circular hull of a closed nowhere dense planar set (Theorems~\ref{thm:vitali}, \ref{thm:osgood}), $L^1$-dominated convergence (Theorem~\ref{thm:L1dom}), and Hurwitz and Rouch\'e theorems via the holomorphic zero function $\nu_f$ (Theorems~\ref{thm:hurwitz}, \ref{thm:rouche}). \S\ref{sec:dynamics} is a short complement on dynamics, and \S\ref{sec:open} lists open problems.

\medskip

\noindent\textbf{Conventions.}
$\HH$ is the algebra of Hamilton quaternions, $\SSS = \{I \in \HH \st \Ree I = 0,\, \norm{I} = 1\} \cong S^2$, $\CC_I = \RR + \RR I$ for $I \in \SSS$, $\DD_R = \{\norm{q} < R\}$, $\DD = \DD_1$. For $q \in \HH$ write $\sphere{q} = \{x + yJ \st J \in \SSS\}$ with $x = \Ree q$, $y = \norm{\Imm q}$ (so $\sphere{q} = \{q\}$ if $q \in \RR$). A set $\Omega \subset \HH$ is \emph{axially symmetric} (or \emph{circular}) if $q \in \Omega \impl \sphere{q} \subset \Omega$. A \emph{symmetric slice domain} is a connected axially symmetric open set meeting $\RR$ (then $\Omega \cap \CC_I$ is connected for every $I$). We use the classical facts below as external inputs.

\begin{proposition}[Classical facts]\label{prop:classical}
Let $G \subset \CC$ be open and $E$ a finite-dimensional complex normed space.
\begin{enumerate}[label=(\alph*),leftmargin=*]
\item (Montel) A family of holomorphic maps $G \to E$ that is locally bounded is relatively compact in $\cO(G; E)$ (topology of locally uniform convergence).
\item (Vitali) If $G$ is connected, $(g_n) \subset \cO(G; E)$ is locally bounded and converges pointwise on a set with an accumulation point in $G$, then $(g_n)$ converges locally uniformly on $G$.
\item (Weierstrass) A locally uniform limit of holomorphic maps is holomorphic.
\item (Hurwitz) If $g_n \to g$ locally uniformly, $g_n$ scalar holomorphic and zero-free on a domain $G$, then $g \equiv 0$ or $g$ is zero-free; if $B \subset G$ is a closed disc with $g \neq 0$ on $\del B$, then $g_n$ and $g$ have the same number of zeros in $B$ (with multiplicity) for $n$ large.
\item (Cauchy estimates, subharmonicity) For $g \in \cO(G; E)$, $\norm{g}$ is subharmonic, and the Taylor coefficients satisfy $\norm{g^{(n)}(z_0)}/n! \leq r^{-n} \max_{\abs{z - z_0} = r} \norm{g}$.
\end{enumerate}
These are standard (all follow from the scalar case by working coordinatewise, plus Hahn--Banach for (e); see~\cite{Conway1978, Rudin1987, Schiff1993}).
\end{proposition}

\section{Preliminaries}\label{sec:prelim}

\subsection{Quaternions}\label{subsec:quaternions}
Write $q = x_0 + x_1 i + x_2 j + x_3 k$, $\conj{q} = x_0 - x_1 i - x_2 j - x_3 k$, $\norm{q}^2 = q \conj{q} = \sum x_\nu^2$. The coordinate map $\HH \to \RR^4$ is a linear isometry, so $(\HH, \norm{\cdot})$ is a real Banach space; in particular it is complete. Moreover $\norm{pq} = \norm{p}\norm{q}$, and $\langle p, q \rangle = \Ree(p \conj{q})$ is the Euclidean inner product. For $I \in \SSS$ and $h \in \HH$ we have $\norm{Ih} = \norm{h}$ and $\langle Ih, h \rangle = 0$. Every $q \in \HH \setminus \RR$ lies in a unique $\CC_I$ with $\Imm q \in \RR_{>0} I$, and $\HH = \bigcup_{I \in \SSS} \CC_I$, $\CC_I \cap \CC_J = \RR$ for $J \neq \pm I$. Polar (``cylindrical'') coordinates $(x, y, I) \mapsto x + y I$, $y > 0$, parametrize $\HH \setminus \RR$ and the Lebesgue measure is
\begin{equation}\label{eq:polar}
dV(x + yI) = y^2 \, dx \, dy \, d\sigma(I),
\end{equation}
where $\sigma$ is the area measure on $\SSS$ ($\sigma(\SSS) = 4\pi$).

\subsection{Unfolding of axially symmetric sets}\label{subsec:unfolding}
For $q = x + yI$ put $\pi(q) = x + i\norm{\Imm q} \in \CC_+$. For an axially symmetric set $\Omega$ define the \emph{unfolded set}
\[
\unf{\Omega} = \{x + iy \in \CC \st x, y \in \RR,\; x + \abs{y}\SSS \subset \Omega\}.
\]
It is symmetric under complex conjugation, $\Omega = \{x + yI \st x + iy \in \unf{\Omega},\, I \in \SSS\}$, and $\unf{\Omega}$ is open when $\Omega$ is open (a tubular neighbourhood of the compact sphere $x_0 + y_0 \SSS$ lies in $\Omega$). For a compact $K \subset \Omega$ put $\axhull{K} = \{x + yI \st x + iy \in \pi(K),\, I \in \SSS\}$ (compact, axially symmetric, $\subset \Omega$) and $\unf{K} = \pi(K) \cup \conj{\pi(K)}$ (compact, $\subset \unf{\Omega}$). Conversely, for compact $L \subset \unf{\Omega}$ the set $K_L = \{x + yI \st x + iy \in L,\, I \in \SSS\}$ is compact in $\Omega$.

\subsection{Stem functions and slice regular functions}\label{subsec:stem}
Let $\CC \otimes \HH = \HH \oplus i\HH$ (with $i$ the central complex unit), $A = A_1 + i A_2$, with Hermitian norm $\norm{A}^2 = \norm{A_1}^2 + \norm{A_2}^2$; thus $\CC \otimes \HH \cong \CC^4$. Let $\Omega$ be open and axially symmetric.

\begin{definition}[Stem functions, slice regularity~\cite{GhiloniPerotti2011}]\label{def:stem}
$\cS(\unf{\Omega})$ is the real vector space of holomorphic maps $F = F_1 + i F_2 \st \unf{\Omega} \to \CC \otimes \HH$ with $F_1(\conj{z}) = F_1(z)$ and $F_2(\conj{z}) = -F_2(z)$ (equivalently $F(\conj{z}) = F(z)^*$, where $(A_1 + iA_2)^* = A_1 - iA_2$). Holomorphy means that $F_1, F_2$ are $\RR^4$-valued $C^1$ functions of $(x, y)$ satisfying $\del_x F_1 = \del_y F_2$, $\del_y F_1 = -\del_x F_2$. A function $f \st \Omega \to \HH$ is \emph{slice regular} if there is $F \in \cS(\unf{\Omega})$ with
\begin{equation}\label{eq:induction}
f(x + yI) = F_1(x + iy) + I F_2(x + iy) \qquad (x + iy \in \unf{\Omega},\, I \in \SSS).
\end{equation}
We write $f = \cI(F)$ and $\SR(\Omega)$ for the set of slice regular functions.
\end{definition}

Formula~\eqref{eq:induction} is well defined: for $y = 0$ we have $F_2(x) = 0$ by oddness, and replacing $(y, I)$ by $(-y, -I)$ gives the same value by parity.

\begin{remark}[Relation to the classical definition]\label{rem:classicaldef}
The original definition of~\cite{GentiliStruppa2007} asks that $f$ be of class $C^1$ and satisfy $(\del_x + I \del_y) f(x + yI) = 0$ on every slice; on a symmetric slice domain this is equivalent to Definition~\ref{def:stem}~\cite{GhiloniPerotti2011, GSS2013}. On axially symmetric sets that do not meet $\RR$ (e.g.\ $\HH \setminus \RR$) slice-wise holomorphy of a $C^1$ function does not imply the Representation Formula, and Definition~\ref{def:stem} is then the correct notion (cf.~\cite{Altavilla2015}). Example~\ref{ex:nonaxial} shows that this distinction matters for compactness.
\end{remark}

\begin{proposition}[Representation Formula and uniqueness]\label{prop:rep}
If $f = \cI(F) \in \SR(\Omega)$ then, for every $I \in \SSS$ and $z = x + iy \in \unf{\Omega}$,
\begin{equation}\label{eq:F1F2}
F_1(z) = \tfrac{1}{2}\bigl(f(x + yI) + f(x - yI)\bigr), \qquad F_2(z) = -\tfrac{1}{2} I \bigl(f(x + yI) - f(x - yI)\bigr),
\end{equation}
so $F$ is uniquely determined by $f$ (and by $f\restr{\Omega \cap \CC_I}$ for any single $I$), and for all $J \in \SSS$
\begin{equation}\label{eq:repform}
f(x + yJ) = \tfrac{1}{2}(1 - JI) f(x + yI) + \tfrac{1}{2}(1 + JI) f(x - yI), \qquad \norm{1 \mp JI} \leq 2.
\end{equation}
\end{proposition}
\begin{proof}
By~\eqref{eq:induction} and parity, $f(x \pm yI) = F_1 \pm I F_2$ at $z = x + iy$; solving gives~\eqref{eq:F1F2} (using $I^{-1} = -I$), and inserting in $F_1 + J F_2$ gives~\eqref{eq:repform}. Finally $\norm{1 \mp JI}^2 = 2 \mp 2\Ree(JI) \leq 4$.
\end{proof}

\begin{lemma}[Norm comparison]\label{lem:normcompare}
Let $f = \cI(F) \in \SR(\Omega)$, $z = x + iy \in \unf{\Omega}$ and $I \in \SSS$. Then
\begin{equation}\label{eq:normF}
\norm{F(z)}^2 = \tfrac{1}{2}\bigl(\norm{f(x + yI)}^2 + \norm{f(x - yI)}^2\bigr), \qquad \norm{f(x + yI)} \leq \sqrt{2}\, \norm{F(z)}.
\end{equation}
Consequently, for every compact $K \subset \Omega$,
\begin{equation}\label{eq:normK}
\sup_K \norm{f} \leq \sqrt{2}\, \sup_{\unf{K}} \norm{F}, \qquad \sup_{\unf{K}} \norm{F} \leq \sup_{\axhull{K}} \norm{f}.
\end{equation}
\end{lemma}
\begin{proof}
With $a = F_1(z)$, $b = F_2(z)$ we have $f(x \pm yI) = a \pm Ib$, and the parallelogram law gives $\norm{a + Ib}^2 + \norm{a - Ib}^2 = 2\norm{a}^2 + 2\norm{Ib}^2 = 2\norm{F}^2$. The second inequality is $\norm{a + Ib} \leq \norm{a} + \norm{b} \leq \sqrt{2}\norm{F}$. For~\eqref{eq:normK} note that $\unf{K} = \pi(K) \cup \conj{\pi(K)}$ and $\norm{F(\conj{z})} = \norm{F(z)}$, and that both points $x \pm yI$ belong to $\axhull{K}$.
\end{proof}

\begin{proposition}[Power series]\label{prop:power}
Let $f \in \SR(\DD_R)$. Then $f(q) = \sum_{n \geq 0} q^n a_n$ on $\DD_R$ with $a_n \in \HH$, the series converging absolutely and locally uniformly, and for $0 < r < R$
\begin{equation}\label{eq:cauchy}
\norm{a_n} \leq r^{-n} \max_{\norm{q} = r} \norm{f(q)}.
\end{equation}
Conversely every such series defines an element of $\SR(\DD_R)$. Moreover $a_n = F^{(n)}(0)/n! =: f^{(n)}(0)/n!$, where $F$ is the stem function.
\end{proposition}
\begin{proof}
$F$ is holomorphic on the disc $D(0, R) \subset \CC$ with values in $\CC^4$, so $F(z) = \sum z^n a_n$ with $a_n \in \CC \otimes \HH$. The symmetry $F(\conj{z}) = F(z)^*$ forces $a_n^* = a_n$, i.e.\ $a_n \in \HH$. Writing $z^n = p_n + i q_n$ with $p_n, q_n$ real, $(x + yI)^n = p_n + I q_n$, hence~\eqref{eq:induction} gives $f(q) = \sum q^n a_n$. The estimate~\eqref{eq:cauchy} follows from Proposition~\ref{prop:classical}(e) and~\eqref{eq:normK} (with $K = \{\norm{q} = r\}$ axially symmetric). The converse is clear since $z \mapsto \sum z^n a_n$ is a stem function.
\end{proof}

\begin{lemma}[A slice determines the function]\label{lem:slicedet}
Let $\Omega$ be axially symmetric open, $I \in \SSS$, and $(f_n) \subset \SR(\Omega)$ such that $f_n\restr{\Omega \cap \CC_I}$ converges locally uniformly on $\Omega \cap \CC_I$. Then $f_n$ converges locally uniformly on $\Omega$ to some $f \in \SR(\Omega)$.
\end{lemma}
\begin{proof}
For compact $L \subset \unf{\Omega}$ the set $\{x + yI \st x + iy \in L\}$ is a compact subset of $\Omega \cap \CC_I$. By~\eqref{eq:F1F2} the stem functions $F^{(n)}$ converge uniformly on $L$ to a map $F$, holomorphic by Weierstrass and satisfying the symmetry condition. Then~\eqref{eq:normK} (applied to $f_n - f$, which is slice regular with stem $F^{(n)} - F$) gives local uniform convergence of $f_n$ to $f = \cI(F)$.
\end{proof}

\section{The topology of $\SR(\Omega)$ and the Montel theorem}\label{sec:montel}

Endow $\SR(\Omega)$ with the seminorms $p_K(f) = \sup_K \norm{f}$, $K \subset \Omega$ compact (topology of locally uniform convergence), and $\cS(\unf{\Omega}) \subset \cO(\unf{\Omega}; \CC^4)$ with the seminorms $q_L(F) = \sup_L \norm{F}$.

\begin{theorem}[Stem isomorphism]\label{thm:stemiso}
The map $\cI \st \cS(\unf{\Omega}) \to \SR(\Omega)$ is an $\RR$-linear bijection and a homeomorphism. Hence $\SR(\Omega)$ is a Fr\'echet space ($\Omega$ is $\sigma$-compact, so countably many seminorms suffice), and $\cS(\unf{\Omega})$ is a closed subspace of $\cO(\unf{\Omega}; \CC^4)$.
\end{theorem}
\begin{proof}
Bijectivity is Proposition~\ref{prop:rep}. By~\eqref{eq:normK}, $q_L(F) \leq p_{K_L}(\cI F)$ and $p_K(\cI F) \leq \sqrt{2}\, q_{\unf{K}}(F)$, so both $\cI$ and $\cI^{-1}$ are continuous. The symmetry condition is closed under locally uniform limits, and holomorphy is by Weierstrass.
\end{proof}

\begin{theorem}[Quaternionic Montel theorem]\label{thm:montel}
Let $\Omega \subset \HH$ be open and axially symmetric (not necessarily connected) and $\cF \subset \SR(\Omega)$. Then $\cF$ is relatively compact in $\SR(\Omega)$ (every sequence has a subsequence converging locally uniformly on $\Omega$ to an element of $\SR(\Omega)$) if and only if $\cF$ is locally uniformly bounded, i.e.\ $\sup_{f \in \cF} \sup_K \norm{f} < \infty$ for every compact $K \subset \Omega$.
\end{theorem}
\begin{proof}
($\impliedby$) Let $(f_n) \subset \cF$ with stem functions $F^{(n)}$. For compact $L \subset \unf{\Omega}$,~\eqref{eq:normK} gives $\sup_L \norm{F^{(n)}} \leq \sup_{K_L} \norm{f_n} \leq M_L < \infty$. By Proposition~\ref{prop:classical}(a) (applied to the open set $\unf{\Omega}$) and a diagonal argument over an exhaustion, a subsequence converges locally uniformly to a holomorphic $F$; the symmetry condition passes to the limit, so $F \in \cS(\unf{\Omega})$, and Theorem~\ref{thm:stemiso} gives $f_{n_k} \to \cI(F)$ in $\SR(\Omega)$. ($\implies$) If $\sup_K \norm{f}$ were unbounded on $\cF$ for some compact $K$, choose $f_n \in \cF$ with $\sup_K \norm{f_n} \geq n$; a locally uniformly convergent subsequence would have bounded $p_K$-seminorms, a contradiction.
\end{proof}

\begin{corollary}[Montel space; unit ball]\label{cor:montelspace}
Every closed bounded subset of $\SR(\Omega)$ is compact. In particular the unit ball $B = \{f \in \SR(\Omega) \st \sup_{\Omega} \norm{f} \leq 1\}$ is compact.
\end{corollary}
\begin{proof}
A bounded set is locally uniformly bounded, hence relatively compact by Theorem~\ref{thm:montel}; $\SR(\Omega)$ is metrizable, so closed + relatively compact = compact. The set $B$ is closed (pointwise inequalities pass to limits) and bounded.
\end{proof}

\begin{corollary}[Compact restriction maps]\label{cor:restriction}
Let $\Omega' \subset \Omega$ be axially symmetric open sets with $\conj{\Omega'}$ compact and contained in $\Omega$. Then the restriction $\SR(\Omega) \to \SR(\Omega')$ maps bounded sets to relatively compact sets. In particular, for $0 < R < R' \leq \infty$ the restriction $\SR(\DD_{R'}) \to \SR(\DD_R)$ is a compact operator.
\end{corollary}
\begin{proof}
A bounded set of $\SR(\Omega)$ is uniformly bounded on the compact set $\conj{\Omega'}$, hence on $\Omega'$; apply Theorem~\ref{thm:montel} on $\Omega'$.
\end{proof}

\begin{remark}\label{rem:otheralgebras}
The proof of Theorem~\ref{thm:montel} uses only that $\CC \otimes \HH$ is a finite-dimensional complex space, that $\SSS$ is compact, and the norm comparison~\eqref{eq:normK} (whose constants then depend on the algebra). It therefore carries over verbatim to slice regular functions with values in other real alternative $*$-algebras in the sense of~\cite{GhiloniPerotti2011} (e.g.\ Clifford algebras and the octonions), on axially symmetric domains.
\end{remark}

\section{Convergence in $\SR(\DD)$ and Taylor coefficients}\label{sec:taylor}

By Proposition~\ref{prop:power}, $f \in \SR(\DD)$ has the expansion $f(q) = \sum q^n a_n(f)$, and the slice derivative $f' = \cI(F')$ has expansion $\sum n q^{n-1} a_n$. If $f_k \to f$ in $\SR(\Omega)$ then $F^{(k)} \to F$ locally uniformly (Theorem~\ref{thm:stemiso}), hence $F^{(k)\prime} \to F'$ locally uniformly by Weierstrass, i.e.\ slice derivatives converge locally uniformly.

Convergence of $a_n(f_k)$ for every $n$ does not by itself force convergence of $(f_k)$ in $\SR(\DD)$; the correct criterion is the following.

\begin{theorem}[Coefficient criterion]\label{thm:coeff}
Let $(f_k) \subset \SR(\DD)$. Then $(f_k)$ converges in $\SR(\DD)$ if and only if
\begin{enumerate}[label=(\roman*),leftmargin=*]
\item $\lim_k a_n(f_k)$ exists in $\HH$ for every $n \geq 0$, and
\item $(f_k)$ is locally uniformly bounded on $\DD$.
\end{enumerate}
\end{theorem}
\begin{proof}
($\implies$) Convergence is uniform on each $\DD_r$, so (ii) holds, and~\eqref{eq:cauchy} gives $\norm{a_n(f_k) - a_n(f)} \leq r^{-n} \sup_{\norm{q} = r} \norm{f_k - f} \to 0$. ($\impliedby$) By Theorem~\ref{thm:montel}, every subsequence of $(f_k)$ has a further subsequence converging in $\SR(\DD)$ to some $g$; by the previous paragraph $a_n(g) = \lim_k a_n(f_k) =: a_n$ for all $n$. Since $g(q) = \sum q^n a_n$ is determined by $(a_n)$, all subsequential limits coincide; in a metric space this implies convergence of the whole sequence.
\end{proof}

\begin{example}[Hypothesis (ii) cannot be dropped]\label{ex:noboundedness}
Let $f_k(q) = k!\, q^k$. For fixed $n$ one has $a_n(f_k) = 0$ for $k > n$, so $a_n(f_k) \to 0$ for every $n$. But for $q \neq 0$, $\norm{f_k(q)} = k!\, \norm{q}^k \to \infty$ because $(k+1)\norm{q} \to \infty$. Thus $(f_k)$ diverges at every point of $\DD \setminus \{0\}$. (The same example works already for holomorphic functions of one complex variable.)
\end{example}

\section{Slices determine functions; Vitali's theorem}\label{sec:vitali}

Fix $I \in \SSS$. Then $\HH$ is a complex vector space ($\cong \CC^2$) for the left multiplication by $I$, and for $\Omega$ open and axially symmetric the map $x + yI \mapsto x + iy$ identifies $\Omega \cap \CC_I$ with $\unf{\Omega}$. We write $\cO_I(\unf{\Omega}; \HH)$ for the maps $h \st \unf{\Omega} \to \HH$ with $(\del_x + I \del_y) h = 0$ (holomorphic maps into $(\HH, I \cdot) \cong \CC^2$).

\begin{proposition}[Extension from one slice]\label{prop:ext}
Let $\Omega \subset \HH$ be open and axially symmetric and $I \in \SSS$. The restriction $f \mapsto f_I := f\restr{\Omega \cap \CC_I}$ is a linear homeomorphism of $\SR(\Omega)$ onto $\cO_I(\unf{\Omega}; \HH)$, with inverse
\begin{equation}\label{eq:extinv}
f(x + yJ) = \tfrac{1}{2}(1 - JI) h(x + iy) + \tfrac{1}{2}(1 + JI) h(x - iy).
\end{equation}
\end{proposition}
\begin{proof}
Injectivity and~\eqref{eq:extinv} are Proposition~\ref{prop:rep}. Conversely let $h \in \cO_I$, write $h(x, y) := h(x + iy)$, and put
\[
F_1(x, y) = \tfrac{1}{2}\bigl(h(x, y) + h(x, -y)\bigr), \qquad F_2(x, y) = -\tfrac{1}{2} I \bigl(h(x, y) - h(x, -y)\bigr).
\]
Then $F_1$ is even and $F_2$ odd in $y$, and $F_1 + I F_2 = h$. Using $h_x = -I h_y$ at $(x, \pm y)$ (here $h_y(x,-y)$ denotes the partial derivative of $h$ in its second variable evaluated at $(x,-y)$),
\[
\del_x F_1 = \tfrac{1}{2}\bigl(-I h_y(x, y) - I h_y(x, -y)\bigr) = \del_y F_2,
\]
\[
\del_y F_1 = \tfrac{1}{2}\bigl(h_y(x, y) - h_y(x, -y)\bigr) = \tfrac{1}{2} I \bigl(h_x(x, y) - h_x(x, -y)\bigr) = -\del_x F_2.
\]
So $F = F_1 + i F_2$ is a stem function and $\cI(F)\restr{\CC_I} = h$. Continuity of both directions follows from~\eqref{eq:normK} and~\eqref{eq:F1F2}.
\end{proof}

\begin{corollary}[Identity principle]\label{cor:identity}
Let $\Omega$ be a symmetric slice domain, $f \in \SR(\Omega)$, and suppose $f$ vanishes on a subset of $\Omega \cap \CC_I$ having an accumulation point in $\Omega \cap \CC_I$ (for some $I$). Then $f \equiv 0$.
\end{corollary}
\begin{proof}
$f_I \in \cO_I(\unf{\Omega}; \HH) \cong \Hol(\unf{\Omega}; \CC^2)$ vanishes on a set with an accumulation point of the connected set $\unf{\Omega}$, hence $f_I \equiv 0$, and $f \equiv 0$ by Proposition~\ref{prop:ext}.
\end{proof}

\begin{theorem}[Vitali]\label{thm:vitali}
Let $\Omega$ be a symmetric slice domain, $(f_n) \subset \SR(\Omega)$ locally uniformly bounded, and suppose $(f_n(q))_n$ converges for every $q$ in a set $E \subset \Omega \cap \CC_I$ ($I \in \SSS$) having an accumulation point in $\Omega \cap \CC_I$. Then $(f_n)$ converges locally uniformly on $\Omega$ to some $f \in \SR(\Omega)$.
\end{theorem}
\begin{proof}
$\unf{\Omega} = \Omega \cap \CC_I$ is connected. The maps $(f_n)_I \in \cO_I(\unf{\Omega}; \HH) \cong \Hol(\unf{\Omega}; \CC^2)$ are locally bounded (compact subsets of $\Omega \cap \CC_I$ are compact in $\Omega$) and converge on $E$; by Proposition~\ref{prop:classical}(b) they converge locally uniformly on $\Omega \cap \CC_I$. Lemma~\ref{lem:slicedet} concludes.
\end{proof}

\section{Osgood-type theorems}\label{sec:osgood}

The classical Osgood theorem states that a pointwise convergent sequence of holomorphic functions converges locally uniformly on a dense open set, with a holomorphic limit there~\cite{Osgood1901}. We prove the quaternionic analogue, identifying the exceptional set exactly.

\begin{theorem}[Osgood for slice regular functions]\label{thm:osgood}
Let $\Omega \subset \HH$ be open and axially symmetric, $(f_n) \subset \SR(\Omega)$, and $f_n(q) \to f(q)$ for every $q \in \Omega$. Let $U$ be the set of $q \in \Omega$ having an axially symmetric open neighbourhood on which $(f_n)$ is uniformly bounded. Then:
\begin{enumerate}[label=(\roman*),leftmargin=*]
\item $U$ is open, axially symmetric and dense in $\Omega$; precisely $U = \{x + yI \st x + iy \in V\}$ where $V \subset \unf{\Omega}$ is the dense open conjugation-symmetric set of points having a neighbourhood on which the stem functions $F^{(n)}$ are uniformly bounded. Thus $\Omega \setminus U$ is the axially symmetric hull of the closed nowhere dense set $\unf{\Omega} \setminus V \subset \CC$.
\item $f\restr{U} \in \SR(U)$ and $f_n \to f$ uniformly on compact subsets of $U$.
\end{enumerate}
\end{theorem}
\begin{proof}
By~\eqref{eq:F1F2}, $F^{(n)}(z)$ converges for every $z \in \unf{\Omega}$. Put $G_k = \{z \in \unf{\Omega} \st \sup_n \norm{F^{(n)}(z)} \leq k\}$; these sets are closed in $\unf{\Omega}$ (continuity), symmetric ($\norm{F(\conj{z})} = \norm{F(z)}$) and cover $\unf{\Omega}$ (convergent sequences are bounded). $\unf{\Omega}$ is locally compact, hence a Baire space, and so is each of its open subsets $W$; applying Baire's theorem to $W = \bigcup_k (G_k \cap W)$ shows $\bigcup_k \intt G_k$ meets every non-empty open $W$. A point has a neighbourhood with $\sup_n \norm{F^{(n)}} < \infty$ iff it lies in some $\intt G_k$; so this union is $V$, open and dense. By~\eqref{eq:normK}, boundedness of $(F^{(n)})$ on a neighbourhood $L$ of $z$ gives boundedness of $(f_n)$ on the axially symmetric open set $\{x + yI \st x + iy \in L \cup \conj{L},\, I \in \SSS\}$, and conversely boundedness of $(f_n)$ on an axially symmetric open set $W \ni q$ gives boundedness of $(F^{(n)})$ on $\unf{W}$ by~\eqref{eq:normF}; hence $U = \{x + yI \st x + iy \in V\}$. (Boundedness on a mere ball around $q$ would only control one of the two values $f(x \pm yI)$ entering~\eqref{eq:normF}.) This set is open, and dense because $\pi$ is an open map on $\HH \setminus \RR$ and $\RR$ has empty interior, so $\Omega \setminus U$ has empty interior. On $V$ the sequence $(F^{(n)})$ is locally bounded, so by Montel (Prop.~\ref{prop:classical}(a)) every subsequence has a locally uniformly convergent sub-subsequence; its limit equals the pointwise limit $F := \lim F^{(n)}$, so the whole sequence converges locally uniformly on $V$ and $F$ is holomorphic (Weierstrass) with $F(\conj{z}) = F(z)^*$. Thus $F \in \cS(V)$, $f = \cI(F)$ on $U$ (both sides are the pointwise limit), and~\eqref{eq:normK} gives uniform convergence on compact subsets of $U$.
\end{proof}

\begin{remark}\label{rem:osgoodrem}
\begin{enumerate}[label=(\alph*),leftmargin=*]
\item The exceptional set may be non-empty already for $n = 1$ complex variable~\cite{Osgood1901}; we do not construct quaternionic examples.
\item If $\sup_n \sup_\Omega \norm{f_n} < \infty$ (or merely local uniform boundedness), then $U = \Omega$ and one recovers Vitali-type convergence: pointwise convergence plus local boundedness implies locally uniform convergence and slice regularity of the limit on all of $\Omega$.
\item By Theorem~\ref{thm:osgood}(i), $\Omega \setminus U$ is the hull of a closed nowhere dense planar set $A$, so by Lemma~\ref{lem:dimhull} $\dimH(\Omega \setminus U) = \dimH(A \setminus \RR) + 2$ if $A \not\subset \RR$. Whether this yields better information than the planar bound is Problem~\ref{prob:exceptional}.
\end{enumerate}
\end{remark}

For the following statement, slice harmonicity involves no coupling between slices, so the result is slice-wise; the elliptic case is the classical one on $\RR^4 \cong \HH$ (applied componentwise), and we include it for completeness.

\begin{theorem}[Osgood for harmonic and elliptic equations]\label{thm:osgoodharm}
\begin{enumerate}[label=(\alph*),leftmargin=*]
\item Let $\Omega \subset \HH$ be open, $I \in \SSS$, and $u_n \st \Omega \cap \CC_I \to \HH$ harmonic (in $(x, y)$) with $u_n \to u$ pointwise. Then there is a dense open $V_I \subset \Omega \cap \CC_I$ on which $u$ is harmonic and $u_n \to u$ locally uniformly. (Apply this to $u_n = f_n\restr{\CC_I}$ for slice harmonic $f_n$.)
\item Let $\Omega \subset \RR^4 \cong \HH$ be open, $L = \sum a_{ij} \del_{ij} + \sum b_i \del_i + c$ with $a_{ij}, b_i, c \in C^{0,\alpha}_{\Loc}(\Omega)$ real, locally uniformly elliptic, $u_n \in C^{2,\alpha}_{\Loc}(\Omega; \HH)$, $L u_n = 0$, $u_n \to u$ pointwise. Then there is a dense open $V \subset \Omega$ with $u_n \to u$ in $C^2_{\Loc}(V)$, $u \in C^{2,\alpha}_{\Loc}(V)$ and $Lu = 0$ on $V$.
\end{enumerate}
\end{theorem}
\begin{proof}
Let $V$ be the set of points having a neighbourhood on which $\sup_n \norm{u_n} < \infty$; as in the proof of Theorem~\ref{thm:osgood} (Baire) it is open and dense in the relevant space.
\begin{enumerate}[label=(\alph*),leftmargin=*]
\item On a disc $B$ with $2B \subset V$, the gradient estimate $\norm{\nabla u_n} \leq C r^{-1} \sup_{2B} \norm{u_n}$ for harmonic functions gives equicontinuity; Arzel\`a--Ascoli and uniqueness of the pointwise limit give locally uniform convergence of the whole sequence, and the mean value property passes to the limit.
\item The interior Schauder estimate~\cite[Cor.\ 6.3]{GT2001} gives $\norm{u_n}_{C^{2,\alpha}(B_r)} \leq C \sup_{B_{2r}} \norm{u_n}$ with $C$ depending only on ellipticity and H\"older norms of the coefficients on a compact set; hence $(u_n)$ is bounded in $C^{2,\alpha}$ on compacts of $V$, hence precompact in $C^2_{\Loc}(V)$. Every limit equals $u$, so $u_n \to u$ in $C^2_{\Loc}(V)$, and $Lu = \lim L u_n = 0$; $u \in C^{2,\alpha}_{\Loc}$ by the uniform bound.
\end{enumerate}
\end{proof}

\section{Dominated convergence}\label{sec:dominated}

An $L^1$ bound does not control the values of a slice regular function through a one-dimensional Cauchy integral (a line integral of an $L^1(\HH)$ function is meaningless since slices have measure zero). The correct tools are the subharmonicity of $\norm{F}$ and the polar formula~\eqref{eq:polar}.

\begin{theorem}[$L^1$-dominated convergence]\label{thm:L1dom}
Let $\Omega \subset \HH$ be open and axially symmetric, $g \in L^1_{\Loc}(\Omega)$, $g \geq 0$, $(f_n) \subset \SR(\Omega)$ with $\norm{f_n} \leq g$ a.e.\ in $\Omega$. Then $(f_n)$ is locally uniformly bounded on $\Omega \setminus \RR$. If moreover $f_n$ converges a.e.\ in $\Omega$, then $(f_n)$ converges locally uniformly on $\Omega \setminus \RR$ to some $f \in \SR(\Omega \setminus \RR)$.
\end{theorem}
\begin{proof}
Let $z_0 = x_0 + i y_0$ with $y_0 > 0$ and $0 < r < y_0$ such that the closed disc $\conj{D(z_0, r)}$ lies in $\unf{\Omega}$; on this disc $y \geq y_0 - r > 0$. Put $K = \{x + yI \st x + iy \in \conj{D(z_0, r)},\, I \in \SSS\} \subset \Omega$ (compact). By Lemma~\ref{lem:normcompare}, $\norm{F} \leq (\norm{f(x + yI)} + \norm{f(x - yI)})/\sqrt{2}$ for every $I$; averaging over $\SSS$ (the sphere is invariant under $I \mapsto -I$),
\[
\norm{F^{(n)}(z)} \leq \frac{\sqrt{2}}{4\pi} \int_{\SSS} g(x + yI) \, d\sigma(I) \quad \text{for a.e.\ } z = x + iy,
\]
by Fubini in~\eqref{eq:polar}. Since $\norm{F^{(n)}}$ is subharmonic,
\[
\norm{F^{(n)}(z_0)} \leq \frac{1}{\pi r^2} \int_{D(z_0, r)} \norm{F^{(n)}} \, dA \leq \frac{\sqrt{2}}{4\pi^2 r^2} \int_K g(q) \norm{\Imm q}^{-2} \, dV(q) \leq \frac{\sqrt{2}\, \norm{g}_{L^1(K)}}{4\pi^2 r^2 (y_0 - r)^2}.
\]
The same estimate holds for $z$ near $z_0$ and for $\conj{z}$ (as $\norm{F(\conj{z})} = \norm{F(z)}$); by~\eqref{eq:normK} $(f_n)$ is locally bounded on $\Omega \setminus \RR$. For the second statement: for a.e.\ $(x, y)$ the set of $I$ for which $x \pm yI$ lies in the exceptional null set is $\sigma$-null (polar formula), so for a.e.\ $z$ both $f_n(x + yI), f_n(x - yI)$ converge for some $I$, hence $F^{(n)}(z)$ converges by~\eqref{eq:F1F2}. A set of full measure has accumulation points in every component of $\unf{\Omega} \setminus \RR$; Vitali (Prop.~\ref{prop:classical}(b)) on each component and Theorem~\ref{thm:stemiso} conclude.
\end{proof}

\begin{remark}[The weight near the real axis]\label{rem:weight}
The weight $\norm{\Imm q}^{-2}$ in the proof comes from the polar formula~\eqref{eq:polar}. It degenerates on the real axis, so Theorem~\ref{thm:L1dom} gives no information on $\Omega \cap \RR$ unless a local $L^\infty$ bound is available (then $U = \Omega$ by Remark~\ref{rem:osgoodrem}(b)). Whether $g \in L^1_{\Loc}(\Omega)$ suffices near $\RR$ is Problem~\ref{prob:L1nearR}.
\end{remark}

\section{Zeros, Hurwitz and Rouch\'e theorems}\label{sec:zeros}

Write $F = (F_0, \ldots, F_3)$ for the coordinates of $F \in \cS(\unf{\Omega})$ with respect to the basis $1, i, j, k$ of $\HH$ over $\CC$ (so $F_m \st \unf{\Omega} \to \CC$ holomorphic and $F_m(\conj{z}) = \conj{F_m(z)}$).

\begin{lemma}[Zero function]\label{lem:zerofun}
For $f = \cI(F) \in \SR(\Omega)$ define $\nu_f(z) = \sum_{m=0}^3 F_m(z)^2$. Then $\nu_f$ is holomorphic on $\unf{\Omega}$, $\nu_f(\conj{z}) = \conj{\nu_f(z)}$, $\nu_f(x) = \norm{F_1(x)}^2 \geq 0$ for real $x$, and
\[
\nu_f(z) = \norm{F_1}^2 - \norm{F_2}^2 + 2i \langle F_1, F_2 \rangle.
\]
Moreover, for $z = x + iy \in \unf{\Omega}$: $\nu_f(z) = 0$ iff $f$ vanishes at some point of the sphere $\sphere{x + yI}$; in that case either $F_1(z) = F_2(z) = 0$ and $f$ vanishes on the whole sphere (or at the point $x$ if $y = 0$), or $f$ vanishes at exactly one point of $\sphere{x + yI}$.
\end{lemma}
\begin{proof}
The formula follows by expanding $(F_m^1 + i F_m^2)^2$ and summing; the symmetry $F_m(\conj{z}) = \conj{F_m(z)}$ gives $\nu_f(\conj{z}) = \conj{\nu_f(z)}$ (equivalently, $\norm{F_1}, \norm{F_2}$ are even and $\langle F_1, F_2\rangle$ is odd in $y$). If $f(x + yJ) = F_1 + J F_2 = 0$ for some $J \in \SSS$ then $\norm{F_1} = \norm{F_2}$ and $\langle F_1, F_2 \rangle = -\langle J F_2, F_2 \rangle = 0$, so $\nu_f(z) = 0$. Conversely, let $\nu_f(z) = 0$, i.e.\ $\norm{F_1} = \norm{F_2}$ and $\langle F_1, F_2 \rangle = 0$. If $F_2 = 0$ then $F_1 = 0$. Otherwise $J := -F_1 F_2^{-1}$ has $\norm{J} = 1$ and $\Ree J = -\langle F_1, F_2 \rangle / \norm{F_2}^2 = 0$, so $J \in \SSS$ and $f(x + yJ) = F_1 + J F_2 = 0$; $J$ is unique since $F_1 + J' F_2 = 0$ forces $J' = -F_1 F_2^{-1}$.
\end{proof}

\begin{definition}[Zero count]\label{def:count}
Let $\Omega$ be axially symmetric open, $\Lambda$ axially symmetric open with $\conj{\Lambda}$ compact and contained in $\Omega$, and $g \in \SR(\Omega)$ with no zeros on $\del \Lambda$. If $z \in \del \unf{\Lambda}$ then $\sphere{z} \subset \del \Lambda$ (indeed $\sphere{z} \subset \conj{\Lambda}$ and $\sphere{z} \cap \Lambda = \emptyset$, since $\Lambda$ is axially symmetric and $z \notin \unf{\Lambda}$), so $\nu_g \neq 0$ on $\del \unf{\Lambda}$ by Lemma~\ref{lem:zerofun}. Hence $\nu_g \not\equiv 0$ on every component of $\unf{\Lambda}$ (the boundary of a component lies in $\del \unf{\Lambda}$), so the zeros of $\nu_g$ in $\unf{\Lambda}$ are finite in number. Put
\[
N(g, \Lambda) := \tfrac{1}{2} \#\{z \in \unf{\Lambda} \st \nu_g(z) = 0\} \quad \text{(with multiplicity)}.
\]
This is a non-negative integer: non-real zeros occur in conjugate pairs of equal multiplicity (Lemma~\ref{lem:zerofun}), and real zeros have even multiplicity since $\nu_g\restr{\RR} \geq 0$ is real analytic.
\end{definition}

\begin{lemma}[Stability of zero counts]\label{lem:countstab}
Let $\Lambda$ be as in Definition~\ref{def:count}, let $\nu_n, \nu$ be holomorphic on an open set containing the compact set $\conj{\unf{\Lambda}}$, with $\nu_n \to \nu$ uniformly on $\conj{\unf{\Lambda}}$ and $\nu \neq 0$ on $\del \unf{\Lambda}$. Then $\nu$ has finitely many zeros in $\unf{\Lambda}$, and for $n$ large $\nu_n$ has the same number of zeros in $\unf{\Lambda}$, counted with multiplicity.
\end{lemma}
\begin{proof}
As in Definition~\ref{def:count}, $\nu \not\equiv 0$ on every component of $\unf{\Lambda}$, so $\nu$ has finitely many zeros $z_1, \dots, z_s$ in $\unf{\Lambda}$ (none on the boundary). Choose pairwise disjoint closed discs $B_l \subset \unf{\Lambda}$ centred at $z_l$ such that $\nu \neq 0$ on $B_l \setminus \{z_l\}$. On the compact set $C = \conj{\unf{\Lambda}} \setminus \bigcup_l \intt B_l$ we have $\abs{\nu} \geq \delta > 0$, so $\nu_n$ has no zeros in $C$ (in particular none near $\del \unf{\Lambda}$) for $n$ large. On each $\del B_l$, $\nu \neq 0$, so by Hurwitz (Proposition~\ref{prop:classical}(d)) $\nu_n$ and $\nu$ have the same number of zeros in $B_l$ for $n$ large.
\end{proof}

\begin{theorem}[Hurwitz]\label{thm:hurwitz}
Let $\Omega$ be a symmetric slice domain, $f_n \to f$ in $\SR(\Omega)$.
\begin{enumerate}[label=(\alph*),leftmargin=*]
\item If every $f_n$ is zero-free, then $f \equiv 0$ or $f$ is zero-free.
\item (Counting version) Let $\Lambda$ be axially symmetric, open, with $\conj{\Lambda}$ compact and contained in $\Omega$, and $f \neq 0$ on $\del \Lambda$. Then $N(f_n, \Lambda) = N(f, \Lambda)$ for all large $n$.
\end{enumerate}
\end{theorem}
\begin{proof}
$\nu_{f_n} \to \nu_f$ locally uniformly (a continuous quadratic form). (a): by Lemma~\ref{lem:zerofun}, $\nu_{f_n}$ is zero-free on the connected set $\unf{\Omega}$; by classical Hurwitz either $\nu_f \equiv 0$ or $\nu_f$ is zero-free. In the first case $F_1(x) = 0$ on $\unf{\Omega} \cap \RR \neq \emptyset$ (as $\Omega \cap \RR \neq \emptyset$), and $F_2(x) = 0$ there by oddness, so $F \equiv 0$ by the identity theorem; in the second $f$ is zero-free by Lemma~\ref{lem:zerofun}. (b): since $\conj{\Lambda} \subset \Omega$ is compact and axially symmetric, $\conj{\unf{\Lambda}}$ is a compact subset of $\unf{\Omega}$, and $f_n \neq 0$ on $\del \Lambda$ for $n$ large (uniform convergence and $\min_{\del\Lambda}\norm{f} > 0$). Apply Lemma~\ref{lem:countstab} with $\nu_n = \nu_{f_n}$, $\nu = \nu_f$.
\end{proof}

\begin{theorem}[Topological Rouch\'e theorem]\label{thm:rouche}
Let $\Omega$ be axially symmetric open, $\Lambda$ axially symmetric open with $\conj{\Lambda}$ compact and contained in $\Omega$, and $f, g \in \SR(\Omega)$ with $\norm{g(q)} < \norm{f(q)}$ for all $q \in \del \Lambda$. Then $N(f, \Lambda) = N(f + g, \Lambda)$.
\end{theorem}
\begin{proof}
For $t \in [0, 1]$ and $q \in \del \Lambda$, $\norm{f(q) + t g(q)} \geq \norm{f(q)} - \norm{g(q)} > 0$. Thus $h_t := f + tg$ has no zeros on $\del \Lambda$, $N(t) := N(h_t, \Lambda)$ is defined, and $\nu_{h_t} = \nu_f + 2t B(F, G) + t^2 \nu_g$ ($B$ the symmetric bilinear form associated with $\nu$) depends continuously on $t$, uniformly on $\conj{\unf{\Lambda}}$. By Lemma~\ref{lem:countstab}, $N$ is locally constant on $[0, 1]$, hence constant.
\end{proof}

\begin{corollary}[Fundamental theorem of algebra]\label{cor:fta}
A polynomial $p(q) = \sum_{k=0}^n q^k a_k$, $a_n \neq 0$, $n \geq 1$, has $N(p, \DD_R) = n$ for $R$ large; in particular $p$ has a zero, and at most $n$ zero spheres/points occur.
\end{corollary}
\begin{proof}
$\nu_p$ is a complex polynomial of degree $2n$ with leading coefficient $\sum_m (a_n^m)^2 = \norm{a_n}^2 \neq 0$; it has $2n$ zeros, all in $\unf{\DD}_R$ for large $R$, so $N = n$, and $\nu_p$ has a zero, so $p$ has a zero by Lemma~\ref{lem:zerofun}.
\end{proof}

\begin{remark}\label{rem:rouche}
For $f(q) = q - p$ one finds $\nu_f = (z - p_0)^2 + \norm{\Imm p}^2$, with zeros $p_0 \pm i \norm{\Imm p}$ (simple if $p \notin \RR$, a double zero if $p \in \RR$), so $N = 1$ in both cases. Theorem~\ref{thm:rouche} applies directly to perturbation problems for roots of quaternionic polynomials.
\end{remark}

\section{Omitted values and normal families}\label{sec:slice}

For $I \in \SSS$ let $\SRI(\Omega) = \{f \in \SR(\Omega) \st f(\Omega \cap \CC_I) \subset \CC_I\}$ and $\SRs(\Omega) = \bigcap_I \SRI(\Omega)$ (slice preserving functions).

\begin{proposition}\label{prop:sliceI}
Let $\Omega$ be axially symmetric and open.
\begin{enumerate}[label=(\alph*),leftmargin=*]
\item $f \in \SRI(\Omega)$ iff its stem function takes values in $\CC \otimes \CC_I$; the map $f \mapsto f_I$ is a linear homeomorphism of $\SRI(\Omega)$ onto $\Hol(\unf{\Omega}; \CC)$ (identify $\CC_I \cong \CC$).
\item $\SRs(\Omega) \cong \{g \in \Hol(\unf{\Omega}) \st g(\conj{z}) = \conj{g(z)}\}$ via $f(x + yJ) = g(x + iy)$ read in $\CC_J$, i.e.\ $f(x + yJ) = \alpha(x, y) + J \beta(x, y)$ with $\alpha, \beta$ real.
\end{enumerate}
\end{proposition}
\begin{proof}
(a) By~\eqref{eq:F1F2}, $F_1, F_2 \in \CC_I$ if $f$ maps $\CC_I$ into $\CC_I$; the rest is Proposition~\ref{prop:ext}. (b) If also $f(\CC_J) \subset \CC_J$ for some $J \neq \pm I$ then $F_1, F_2 \in \CC_I \cap \CC_J = \RR$, so $F$ is $\CC$-valued with $F(\conj{z}) = \conj{F(z)}$; the converse is clear from~\eqref{eq:induction}.
\end{proof}

\begin{lemma}[Norm sandwich]\label{lem:sandwich}
Let $f \in \SRI(\Omega)$, $h = f_I$, $z = x + iy \in \unf{\Omega}$ and $J \in \SSS$. Then $\norm{f(x + yJ)}^2$ is a convex combination of $\norm{h(z)}^2$ and $\norm{h(\conj{z})}^2$; in particular
\[
\min\{\norm{h(z)}, \norm{h(\conj{z})}\} \leq \norm{f(x + yJ)} \leq \max\{\norm{h(z)}, \norm{h(\conj{z})}\}.
\]
\end{lemma}
\begin{proof}
Write $J = aI + bK$ with $a = \langle J, I \rangle \in [-1, 1]$, $K \in \SSS$, $K \perp \CC_I$ (if $b = 0$ take any such $K$). Since $F_1, F_2 \in \CC_I$ and $K F_2 \perp \CC_I$, $\norm{F_1 + J F_2}^2 = \norm{F_1}^2 + \norm{F_2}^2 + 2a \langle F_1, I F_2 \rangle$. The same computation with $J = \pm I$ gives $\norm{h(z)}^2 = s + 2t$, $\norm{h(\conj{z})}^2 = s - 2t$, with $s = \norm{F_1}^2 + \norm{F_2}^2$, $t = \langle F_1, I F_2 \rangle$. Hence $\norm{f(x + yJ)}^2 = s + 2at = \frac{1+a}{2} \norm{h(z)}^2 + \frac{1-a}{2} \norm{h(\conj{z})}^2$.
\end{proof}

Let $W \subset \HH$ (or $W \subset \CC$) be open. A family $\cF$ of continuous maps on $W$ is \emph{normal in the extended sense} on $W$ if every sequence in $\cF$ has a subsequence which either converges locally uniformly on $W$ to a continuous map, or satisfies $\norm{f_{n_k}} \to \infty$ locally uniformly on $W$. For families in $\SR(\Omega)$ with $W = \Omega$ axially symmetric, the limit in the first alternative lies in $\SR(\Omega)$ by Theorem~\ref{thm:stemiso}; for families of holomorphic functions on a planar domain this is the usual notion.

\begin{theorem}[Transfer principle]\label{thm:transfer}
Let $\Omega$ be a symmetric slice domain, $I \in \SSS$ and $\cF \subset \SRI(\Omega)$. Then $\cF$ is normal in the extended sense if and only if $\cF_I = \{f_I \st f \in \cF\}$ is normal in the extended sense on the domain $\Omega \cap \CC_I \cong \unf{\Omega}$. Moreover $\cF$ is relatively compact in $\SR(\Omega)$ iff it is locally bounded.
\end{theorem}
\begin{proof}
($\implies$) restricting to $\Omega \cap \CC_I$ preserves both alternatives. ($\impliedby$) Let $(f_n) \subset \cF$, $h_n = f_{n,I}$. If a subsequence $h_{n_k}$ converges locally uniformly to a holomorphic $h$, then $f_{n_k}$ converges in $\SR(\Omega)$ by Lemma~\ref{lem:slicedet}. If $\norm{h_{n_k}} \to \infty$ locally uniformly, then for a compact $K \subset \Omega$ the set $\unf{K}$ is compact and conjugation symmetric, so $\min(\norm{h_{n_k}(z)}, \norm{h_{n_k}(\conj{z})}) \to \infty$ uniformly for $z \in \pi(K)$, and Lemma~\ref{lem:sandwich} gives $\norm{f_{n_k}} \to \infty$ uniformly on $K$. The last statement is Theorem~\ref{thm:montel}.
\end{proof}

\begin{theorem}[Montel criterion]\label{thm:montelslice}
Let $\Omega$ be a symmetric slice domain, $I \in \SSS$, $a_1 \neq a_2 \in \CC_I$ and $\cF \subset \SRI(\Omega)$ with $f(q) \neq a_1, a_2$ for all $q \in \Omega \cap \CC_I$, $f \in \cF$. Then $\cF$ is normal in the extended sense.
\end{theorem}
\begin{proof}
By the classical fundamental normality test, $\cF_I$ is normal in the extended sense on $\unf{\Omega}$; apply Theorem~\ref{thm:transfer}.
\end{proof}

\begin{example}[The hypothesis $f(\CC_I) \subset \CC_I$ is essential]\label{ex:transferfail}
Take $I = i$ and $f_n(q) = q + e^{nq} j = q + \sum_{k \geq 0} q^k \tfrac{n^k}{k!} j \in \SR(\HH)$. For $z = x + iy \in \CC_i$ we have $e^{nz} \in \CC_i$, hence $e^{nz} j \in \CC_i\, j = \operatorname{span}_\RR\{j, k\}$, which is orthogonal to $\CC_i$ in $\HH \cong \RR^4$. Consequently $f_n(z) = z + e^{nz} j$ has a non-zero $\{j,k\}$-component (of norm $e^{nx} > 0$), so $f_n(z) \notin \CC_i$: $f_n$ omits every value of $\CC_i$ on $\CC_i$. By Pythagoras,
\[
\norm{f_n(z)}^2 = \abs{z}^2 + e^{2nx} \qquad (z = x + iy \in \CC_i).
\]
In particular, on $\DD$, $\norm{f_n(1/2)}^2 = \tfrac14 + e^{n} \to \infty$ whereas $\norm{f_n(-1/2)}^2 = \tfrac14 + e^{-n} \to \tfrac14$. Hence no subsequence converges locally uniformly on $\DD$ (it would be bounded at $1/2$), and none diverges to $\infty$ locally uniformly (it stays bounded at $-1/2$): $\{f_n\}$ is not normal in the extended sense. The choice $I = i$ matters: the orthogonality $e^{nz} j \perp \CC_I$ requires $I \perp j$, and for $I = \pm j$ the functions $f_n$ preserve $\CC_I$. (Cf.\ the family $q + j$ in Remark~\ref{rem:picardfail} below.)
\end{example}

\begin{theorem}[Picard-type theorem]\label{thm:picardslice}
Let $f \st \HH \to \HH$ be entire slice regular with $f(\CC_I) \subset \CC_I$ for some $I$, and suppose $f$ omits two distinct values $a_1, a_2 \in \CC_I$ on $\CC_I$. Then $f$ is constant.
\end{theorem}
\begin{proof}
$f_I \st \CC \to \CC$ is entire and omits two values, hence is constant $= c$ by Picard's little theorem. The constant function $c$ is slice regular and has the same restriction to $\CC_I$, so $f \equiv c$ by Proposition~\ref{prop:ext}.
\end{proof}

\begin{remark}[Necessity of the slice-preserving hypothesis]\label{rem:picardfail}
For $I \neq \pm j$ (e.g.\ $I = i$), $f(q) = q + j$ is entire slice regular and $f(z) = z + j \notin \CC_I$ for $z \in \CC_I$ (since $j \notin \CC_I$), so it omits every value of $\CC_I$ on $\CC_I$ and is non-constant: the condition $f(\CC_I) \subset \CC_I$ cannot be dropped from Theorem~\ref{thm:picardslice}, because $f_I$ is then a map into $\CC^2$ and the one-variable theorem does not apply. The general quaternionic situation is different: by~\cite{BW2020} there are non-constant entire slice regular functions omitting any three prescribed quaternions (and even $f(\HH) = \HH \setminus \CC_I$), whereas five generic values~\cite{BW2020}, or four affinely independent values~\cite{RZ2026}, force constancy. The normal-family analogue is Problem~\ref{prob:picard}; Proposition~\ref{prop:omittednec} below shows how the two questions are related.
\end{remark}

\begin{proposition}[Omitted values and normality]\label{prop:omittednec}
For a finite set $A \subset \HH$ consider the statement

\smallskip
\noindent$(\mathrm{M}_A)$\; \emph{every family $\cF \subset \SR(\DD)$ of functions omitting all values of $A$ is normal in the extended sense on $\DD$.}

\smallskip
\begin{enumerate}[label=(\alph*),leftmargin=*]
\item If $(\mathrm{M}_A)$ holds, then every entire slice regular function omitting all values of $A$ is constant.
\item Consequently $(\mathrm{M}_A)$ fails if $\# A \leq 3$, and it fails if $\# A = 4$ and $A$ is affinely dependent in $\HH \cong \RR^4$.
\end{enumerate}
In particular, a proof of $(\mathrm{M}_A)$ for all affinely independent $A$ with $\#A = 4$ would contain the four-point Picard theorem of Ren and Zhao~\cite{RZ2026}.
\end{proposition}
\begin{proof}
(a) Let $f = \cI(F)$ be entire slice regular and omit $A$. For $n \geq 1$ put $f_n(q) = f(nq)$. Then $f_n \in \SR(\DD)$ (its stem function is $z \mapsto F(nz)$) and $f_n$ omits $A$. By $(\mathrm{M}_A)$ some subsequence $(f_{n_k})$ either converges locally uniformly on $\DD$ or satisfies $\norm{f_{n_k}} \to \infty$ locally uniformly. The second alternative is impossible because $\norm{f_n(0)} = \norm{f(0)}$ for all $n$. So $f_{n_k}$ converges uniformly on the compact set $\conj{\DD_{1/2}}$ to a continuous function, whence
\[
M := \sup_k \sup_{\norm{q} \leq 1/2} \norm{f(n_k q)} < \infty .
\]
Since $n_k \to \infty$, we get $\norm{f} \leq M$ on $\HH$. By~\eqref{eq:normF}, $\norm{F(z)}^2 = \tfrac12\bigl(\norm{f(x+yI)}^2 + \norm{f(x-yI)}^2\bigr) \leq M^2$, so $F$ is a bounded entire function with values in $\CC^4$. By Liouville's theorem $F$ is constant, and so is $f = \cI(F)$.

(b) By~\cite[Prop.~6.1]{BW2020}, for any three quaternions there is a non-constant entire slice regular function omitting them, hence omitting any subset of them. If $\#A = 4$ and $A$ is affinely dependent, then $A$ lies in a real affine $2$-plane $P \subset \HH$, and there is a non-constant entire slice regular $f$ with $f(\HH) = \HH \setminus P$ (\cite[Prop.~5.1 and Prop.~6.1]{BW2020}; see~\cite[Cor.~1.3]{RZ2026}). In both cases (a) shows that $(\mathrm{M}_A)$ fails.
\end{proof}

\begin{remark}[Two omitted values on one slice do not give normality]\label{rem:twovalues}
It is tempting to transplant Montel's fundamental criterion to $\SR(\DD)$ by asking that all $f \in \cF$ omit two fixed values $a_1 \neq a_2$ lying on a common slice $\CC_I$, arguing on $\DD \cap \CC_I$ after an affine change of variable. This is false, already in the extended sense. Indeed, by~\cite{BW2020} there is a non-constant entire slice regular $f$ with $f(\HH) = \HH \setminus \CC_I$; after a translation in the argument we may assume $f'(0) \neq 0$ (here $f'$ is the slice derivative). Then $f$ omits $a_1, a_2$, and so does every $f_n(q) = f(nq)$, but $f_n(0) = f(0)$ stays bounded while $f_n'(0) = n f'(0) \to \infty$, so no subsequence converges locally uniformly or diverges locally uniformly to $\infty$. The point is that $f|_{\CC_I}$ is $\HH$-valued, hence a pair of complex holomorphic functions, and omitting two points of $\CC_I$ imposes no condition on the second component. This is the mechanism behind Proposition~\ref{prop:omittednec} and Problem~\ref{prob:picard}. (Even for \emph{constants} the unmodified statement fails: $f_n \equiv n+1$ omit $0$ and $1$ and diverge, so normality must always be understood in the extended sense.)
\end{remark}

\subsection*{Families omitting a ball}

A bound at one point does not make the problem easier: by the dilation argument in the proof of Proposition~\ref{prop:omittednec}(a), a Schottky-type theorem for four affinely independent values would again imply~\cite{RZ2026}. Stronger hypotheses on the omitted set are needed. We show that the omission of an open ball (and, more generally, of a closed set separating $\HH$) gives complete Schottky and Montel theorems; the proof combines the Montel theorem (Theorem~\ref{thm:montel}) and the Hurwitz mechanism of Theorem~\ref{thm:hurwitz} through the stem function of the regular reciprocal.

For $w = (w_0, w_1, w_2, w_3) \in \CC^4 \cong \CC \otimes \HH$ (coordinates with respect to $1, i, j, k$) put
\[
\cN(w) = \sum_{m=0}^3 w_m^2, \qquad w^{\mathrm{c}} = (w_0, -w_1, -w_2, -w_3),
\]
so that $w^{\mathrm c} = \conj{A} + i\conj{B}$ is the $\CC$-linear quaternionic conjugate of $w = A + iB$ ($A, B \in \HH$). Clearly $\norm{w^{\mathrm c}} = \norm{w}$ and $\cN(w^{\mathrm c}) = \cN(w)$, and $\nu_f = \cN \circ F$ for $f = \cI(F)$ (Lemma~\ref{lem:zerofun}).

\begin{lemma}[Reciprocal estimate]\label{lem:recip}
Let $w = A + iB$ with $A, B \in \HH$ and $\cN(w) \neq 0$. Put $S = \norm{w}^2 = \norm{A}^2 + \norm{B}^2$, $m = \min_{J \in \SSS} \norm{A + JB}^2$ and $V = \cN(w)^{-1} w^{\mathrm c}$. Then $\abs{\cN(w)} \leq S$, $\abs{\cN(w)}^2 \geq m^2$,
\[
\frac{\abs{\cN(w)}^2}{2S} \leq m \leq \frac{\abs{\cN(w)}^2}{S}, \qquad \text{i.e.} \qquad \frac{1}{2\norm{V}^2} \leq m \leq \frac{1}{\norm{V}^2},
\]
and $\cN(V) = 1/\cN(w)$.
\end{lemma}
\begin{proof}
Write $p = A\conj{B} = p_0 + \mathbf p$ with $p_0 = \Ree p = \langle A, B\rangle$ and $\mathbf p = \Imm p$. For $J \in \SSS$,
\[
\norm{A + JB}^2 = S + 2\langle A, JB\rangle, \qquad \langle A, JB\rangle = \Ree\bigl(A\,\conj{JB}\bigr) = -\Ree(pJ) = \langle \mathbf p, J\rangle,
\]
since $\conj{JB} = -\conj{B}J$, $\Ree(p_0 J) = 0$ and $\Ree(\mathbf p J) = -\langle \mathbf p, J\rangle$. As $J$ runs over $\SSS$, $\langle \mathbf p, J\rangle$ fills $[-\norm{\mathbf p}, \norm{\mathbf p}]$, so $m = S - 2\norm{\mathbf p}$ and the maximum of $\norm{A + JB}^2$ is $S + 2\norm{\mathbf p}$. Next $\cN(w) = \norm{A}^2 - \norm{B}^2 + 2i\langle A, B\rangle$, and $\norm{\mathbf p}^2 = \norm{p}^2 - p_0^2 = \norm{A}^2\norm{B}^2 - \langle A, B\rangle^2$, hence
\[
\abs{\cN(w)}^2 = S^2 - 4\norm{A}^2\norm{B}^2 + 4\langle A, B\rangle^2 = S^2 - 4\norm{\mathbf p}^2 = m\,(S + 2\norm{\mathbf p}).
\]
Thus $\abs{\cN(w)} \leq S$, so $0 \leq 2\norm{\mathbf p} \leq S$ and $S \leq S + 2\norm{\mathbf p} \leq 2S$, which gives the double inequality; and $S + 2\norm{\mathbf p} \geq m$ gives $\abs{\cN(w)}^2 \geq m^2$. Finally $\norm{V}^2 = S/\abs{\cN(w)}^2$ and $\cN(V) = \cN(w^{\mathrm c})/\cN(w)^2 = 1/\cN(w)$.
\end{proof}

\begin{theorem}[Schottky-type bound and Montel criterion for omitted balls]\label{thm:ball}
Let $\Omega$ be a symmetric slice domain, $a \in \HH$, $r > 0$, and let
\[
\cB(a, r) = \bigl\{f \in \SR(\Omega) \st \norm{f(q) - a} \geq r \ \text{for all } q \in \Omega\bigr\}
\]
be the class of slice regular functions omitting the open ball $B(a, r)$.
\begin{enumerate}[label=(\alph*),leftmargin=*]
\item (Schottky-type bound) Let $q_0 \in \Omega$, $z_0 = \Ree q_0 + i\norm{\Imm q_0} \in \unf{\Omega}$ and $L \subset \unf{\Omega}$ compact, and let $C = C(L, z_0, \unf{\Omega}) \geq 1$ be a Harnack constant, i.e.\ $u(z) \leq C\,u(z_0)$ on $L$ for every non-negative harmonic function $u$ on $\unf{\Omega}$. Then every $f \in \cB(a, r)$ with $\max_{\sphere{q_0}} \norm{f} \leq M$ satisfies
\[
\sup_{K_L} \norm{f - a} \leq \sqrt{2}\, r \Bigl(\frac{M + \norm{a}}{r}\Bigr)^{2C}, \qquad K_L = \{x + yJ \st x + iy \in L,\; J \in \SSS\}.
\]
\item (Montel criterion) $\cB(a, r)$ is normal in the extended sense: every sequence in $\cB(a, r)$ has a subsequence which either converges in $\SR(\Omega)$ to an element of $\cB(a, r)$, or satisfies $\norm{f_{n_k}} \to \infty$ locally uniformly on $\Omega$. Moreover, for every $q_0 \in \Omega$ and $M > 0$ the set $\{f \in \cB(a, r) \st \max_{\sphere{q_0}}\norm{f} \leq M\}$ is compact in $\SR(\Omega)$.
\end{enumerate}
\end{theorem}
\begin{proof}
Let $f \in \cB(a, r)$ with stem function $F$, and put $G = \unf{\Omega}$ (a domain, since $\Omega$ is a symmetric slice domain), $w = F - a$ (the stem function of $f - a$), $\nu = \cN \circ w = \nu_{f - a}$ and $V = \nu^{-1}w^{\mathrm c}$. Since $f - a$ has no zeros, $\nu$ is a zero-free holomorphic function on $G$ (Lemma~\ref{lem:zerofun}). For $z = x + iy \in G$ the sphere $\sphere{x + yI}$ lies in $\Omega$, and $\norm{f - a} \geq r$ there; so the number $m(z)$ of Lemma~\ref{lem:recip} (with $A = F_1(z) - a$, $B = F_2(z)$) satisfies $m(z) \geq r^2$. Lemma~\ref{lem:recip} yields
\begin{equation}\label{eq:ballbounds}
\abs{\nu(z)} \geq r^2, \qquad \norm{V(z)} \leq r^{-1}, \qquad \norm{w(z)} = \abs{\nu(z)}\,\norm{V(z)}, \qquad m(z) \geq \frac{1}{2\norm{V(z)}^2}.
\end{equation}

(a) The function $u = \log(\abs{\nu}/r^2)$ is harmonic and non-negative on $G$. By Harnack, $\abs{\nu(z)} \leq r^2 (\abs{\nu(z_0)}/r^2)^C$ for $z \in L$. By~\eqref{eq:normF} applied to $f - a$,
\[
\abs{\nu(z_0)} \leq \norm{w(z_0)}^2 = \tfrac12\bigl(\norm{f(x_0 + y_0 I) - a}^2 + \norm{f(x_0 - y_0 I) - a}^2\bigr) \leq (M + \norm{a})^2 .
\]
Hence, by~\eqref{eq:ballbounds}, $\norm{w(z)} \leq \abs{\nu(z)}/r \leq r\bigl((M + \norm{a})/r\bigr)^{2C}$ on $L$, and $\norm{f - a} \leq \sqrt2\,\norm{w}$ on $K_L$ by~\eqref{eq:normF}.

(b) Let $(f_n) \subset \cB(a, r)$ and let $w_n$, $\nu_n$, $V_n$ be as above. By~\eqref{eq:ballbounds}, $\norm{V_n} \leq 1/r$ on $G$, so by Montel (Proposition~\ref{prop:classical}(a)) a subsequence (not relabelled) converges locally uniformly on $G$ to a holomorphic $V$. The coordinates of $V_n$ satisfy $V_{n,m}(\conj z) = \conj{V_{n,m}(z)}$ (Lemma~\ref{lem:zerofun} and the form of $w^{\mathrm c}$), and so do those of $V$. Moreover $\cN(V_n) = 1/\nu_n$ is zero-free, so by Hurwitz (Proposition~\ref{prop:classical}(d)) either $\cN(V)$ is zero-free on $G$, or $\cN(V) \equiv 0$.

\emph{Case 1: $\cN(V)$ zero-free.} Then $\nu_n = 1/\cN(V_n) \to 1/\cN(V)$ locally uniformly, and $w_n = \nu_n V_n^{\mathrm c} \to V^{\mathrm c}/\cN(V)$ locally uniformly. The limit stem function satisfies the symmetry condition, so $f_n \to f$ in $\SR(\Omega)$ by Theorem~\ref{thm:stemiso}, and $\norm{f - a} \geq r$ pointwise.

\emph{Case 2: $\cN(V) \equiv 0$.} For real $x \in G$ the vector $V(x)$ has real coordinates, hence $0 = \cN(V(x)) = \sum_m V_m(x)^2 = \norm{V(x)}^2$, so $V = 0$ on the non-empty open set $G \cap \RR$ (non-empty because $\Omega \cap \RR \neq \emptyset$), and therefore $V \equiv 0$ on the domain $G$. Then $V_n \to 0$ locally uniformly, and by~\eqref{eq:ballbounds} $m_n(z) \geq 1/(2\norm{V_n(z)}^2) \to \infty$ locally uniformly on $G$. Since $\norm{f_n(q) - a}^2 \geq m_n(\pi(q))$ and $\pi(K)$ is a compact subset of $G$ for compact $K \subset \Omega$, we get $\norm{f_n} \to \infty$ locally uniformly on $\Omega$.

Finally, by (a) the set $\{f \in \cB(a, r) \st \max_{\sphere{q_0}} \norm{f} \leq M\}$ is locally uniformly bounded (every compact $K \subset \Omega$ lies in $K_L$ with $L = \pi(K)$), hence relatively compact by Theorem~\ref{thm:montel}; it is closed since the defining inequalities pass to locally uniform limits.
\end{proof}

\begin{remark}\label{rem:reciprocal}
One checks that $V$ is the stem function of the regular reciprocal $(f - a)^{-*} = \bigl((f - a)^s\bigr)^{-1}(f - a)^c$ of~\cite{GSS2013}, and that $\nu_{f-a}$ is the stem function of the symmetrization $(f - a)^s$. Thus Theorem~\ref{thm:ball} is the quaternionic form of the one-variable fact that $1/(f - a)$ is bounded by $1/r$ when $f$ omits the disc $D(a, r)$. The only genuinely quaternionic step is Case 2, where the symmetry of the stem function on the real axis excludes a non-zero limit $V$ with $\cN(V) \equiv 0$ (a limit of rank one); this is the same mechanism as in Theorem~\ref{thm:hurwitz}(a), and it uses $\Omega \cap \RR \neq \emptyset$.
\end{remark}

\begin{corollary}[Omitted balls and separating sets]\label{cor:separating}
\begin{enumerate}[label=(\alph*),leftmargin=*]
\item An entire slice regular function omitting an open ball is constant.
\item Let $\Omega$ be a symmetric slice domain and $E \subset \HH$ a closed set such that $\HH \setminus E$ is disconnected (for instance a real affine hyperplane or a $3$-sphere). Then the family of all $f \in \SR(\Omega)$ omitting $E$ is normal in the extended sense.
\end{enumerate}
\end{corollary}
\begin{proof}
(a) Let $f$ be entire and omit $B(a, r)$, and put $f_n(q) = f(nq)$, $n \geq 1$. Then $f_n \in \cB(a, r)$ on $\Omega = \DD$ and $\norm{f_n(0)} = \norm{f(0)} =: M$. Apply Theorem~\ref{thm:ball}(a) with $q_0 = 0$ and $L = \{\abs{z} \leq 1/2\}$: the Harnack constant is independent of $n$, so $\sup_{\norm{q} \leq 1/2} \norm{f(nq)} \leq M'$ for all $n$, where $M'$ does not depend on $n$. Hence $f$ is bounded on $\HH$, so $F$ is bounded and entire, and $f$ is constant as in the proof of Proposition~\ref{prop:omittednec}(a).

(b) Let $U_1 \neq U_2$ be components of the open set $\HH \setminus E$ and choose balls $B(a_i, r_i) \subset U_i$. If $f$ omits $E$, then $f(\Omega)$ is connected and contained in $\HH \setminus E$, hence in one component; so $f$ omits $B(a_1, r_1)$ or $B(a_2, r_2)$, i.e.\ $f \in \cB(a_1, r_1) \cup \cB(a_2, r_2)$. A sequence in the family has a subsequence in one of the two classes, and Theorem~\ref{thm:ball}(b) applies.
\end{proof}

\begin{remark}[Which omitted sets suffice?]\label{rem:whichsets}
By Proposition~\ref{prop:omittednec} and~\cite{BW2020}, no set contained in a real affine $2$-plane suffices (in particular no set of at most three points, nor four affinely dependent points), whereas by Theorem~\ref{thm:ball} and Corollary~\ref{cor:separating} every set with non-empty interior, and every closed separating set, does. The cases of four affinely independent points (Problem~\ref{prob:picard}) and of non-separating $3$-dimensional sets (Problem~\ref{prob:intermediate}) are open.
\end{remark}

\begin{corollary}[Miranda's criterion]\label{cor:miranda}
Let $\Omega$ be a symmetric slice domain and $\cF \subset \SRI(\Omega)$ with $f_I(z) \neq 0$ and $f'_I(z) \neq 1$ for all $z \in \Omega \cap \CC_I$ and $f \in \cF$ (derivative along the slice). Then $\cF$ is normal in the extended sense.
\end{corollary}
\begin{proof}
Miranda's theorem~\cite{Miranda1935} (see~\cite{Schiff1993, Chuang1993}) says that a family of holomorphic functions with $f \neq 0$, $f' \neq 1$ is normal; apply Theorem~\ref{thm:transfer}.
\end{proof}

\begin{remark}[Bloch's principle and Zalcman's lemma]\label{rem:bloch}
Theorem~\ref{thm:transfer} is the rigorous form of Bloch's principle in our setting: any theorem asserting normality of families of one-variable holomorphic functions defined by a condition on $f, f', \ldots$ (Montel, Miranda, Gu, Hayman-type criteria, \ldots) transfers verbatim to $\SRI(\Omega)$ for conditions imposed on $f_I$. No ``quaternionic Zalcman lemma'' is required: if $\cF \subset \SRI(\Omega)$ is not normal at $q_0 \in \Omega \cap \CC_I$, the classical Zalcman--Pang lemma~\cite{Zalcman1998} applied to $\cF_I$ furnishes the rescalings, and Proposition~\ref{prop:ext} extends the (entire, nonconstant) limit uniquely to an element of $\SRI(\HH)$. The restriction to $\SRI(\Omega)$ is necessary: for $\HH$-valued $f_I$ (maps into $\CC^2$) the omitted-value criteria fail, as Example~\ref{ex:transferfail} shows.
\end{remark}

\begin{theorem}[Compactness of slice schlicht functions]\label{thm:schlicht}
Let $\cS_I$ be the set of $f \in \SRI(\DD)$ with $f(0) = 0$, $f'(0) = 1$ and $f\restr{\DD \cap \CC_I}$ injective. Then $\cS_I$ is compact in $\SR(\DD)$, and $\norm{f(q)} \leq r/(1 - r)^2$ for $\norm{q} = r < 1$, $f \in \cS_I$.
\end{theorem}
\begin{proof}
$f_I$ is a classical schlicht function; the Koebe growth theorem gives $\norm{f_I(z)} \leq \abs{z}/(1 - \abs{z})^2$, and the same bound holds at $\conj{z}$ since $\abs{\conj{z}} = \abs{z}$; so Lemma~\ref{lem:sandwich} gives $\norm{f(q)} \leq r/(1 - r)^2$ for $\norm{q} = r$. Hence $\cS_I$ is locally bounded and, by Theorem~\ref{thm:montel}, relatively compact. If $f_n \to f$ in $\SR(\DD)$, then $f \in \SRI(\DD)$, $f(0) = 0$, $f'(0) = 1$, and $f_{n,I} \to f_I$ locally uniformly; by Hurwitz's theorem the limit of injective holomorphic functions is injective or constant, and it is not constant since $f'(0) = 1$. So $f \in \cS_I$.
\end{proof}

\begin{remark}\label{rem:schlichtfail}
No Koebe-type bound can hold for functions merely injective on one slice when $f_I$ is allowed to take values in $\HH \cong \CC^2$: $f_n(q) = q + n q^2 j$ is injective on $\CC_I$ (its first component $z$ is), satisfies $f_n(0) = 0$, $f_n'(0) = 1$ and $\sup_{\norm{q} = 1/2} \norm{f_n} \geq n/4 - 1/2 \to \infty$. Compactness for the class of functions injective on every slice therefore requires a different argument (Problem~\ref{prob:schlicht}).
\end{remark}

\section{Non-axially symmetric domains}\label{sec:nonaxial}

For an arbitrary open $\Omega \subset \HH$ let $\SRGS(\Omega)$ be the set of $C^1$ functions with $(\del_x + I \del_y) f(x + yI) = 0$ on $\Omega \cap \CC_I$ for every $I \in \SSS$~\cite{GentiliStruppa2007}. Put $\Omega^\flat = \{q \in \Omega \st \sphere{q} \subset \Omega\}$, and let $\Omega^\flat_\RR$ be the union of those connected components of $\Omega^\flat$ that meet $\RR$.

\begin{lemma}[Quantitative local circularity]\label{lem:localcirc}
$\Omega^\flat$ is open and is the largest axially symmetric subset of $\Omega$. If $q_0 = x_0 + y_0 I_0 \in \Omega^\flat$, $z_0 = x_0 + i y_0$ and $\delta = \dist(\sphere{q_0}, \HH \setminus \Omega) > 0$, then the tube
\[
T_\delta(q_0) = \{x + yJ \st y \geq 0,\, J \in \SSS,\, \abs{x + iy - z_0} < \delta\}
\]
is an axially symmetric open set with $\sphere{q_0} \subset T_\delta(q_0) \subset \Omega^\flat$.
\end{lemma}
\begin{proof}
If $\sphere{q_0} \subset \Omega$ then $\delta > 0$ since $\sphere{q_0}$ is compact and $\Omega$ open. For $w = x + yJ \in T_\delta$ ($y \geq 0$), the point $p = x_0 + y_0 J \in \sphere{q_0}$ satisfies $\norm{w - p} = \norm{(x - x_0) + J(y - y_0)} = \abs{x + iy - z_0} < \delta$, so $w \in B(p, \delta) \subset \Omega$. $T_\delta = \{q \st \pi(q) \in D(z_0, \delta)\}$ is open ($\pi$ is continuous) and axially symmetric, so $T_\delta \subset \Omega^\flat$; this shows that $\Omega^\flat$ is open. Maximality is clear.
\end{proof}

\begin{proposition}[Reduction to $\Omega^\flat_\RR$]\label{prop:reduction}
If $f \in \SRGS(\Omega)$, then $f\restr{C} \in \SR(C)$ (in the sense of Definition~\ref{def:stem}) for every connected component $C$ of $\Omega^\flat$ meeting $\RR$. Consequently Theorems~\ref{thm:montel}, \ref{thm:vitali}, \ref{thm:osgood}, \ref{thm:hurwitz} and~\ref{thm:rouche} apply on every such component, with all constants controlled on the tubes of Lemma~\ref{lem:localcirc}.
\end{proposition}
\begin{proof}
$C$ is a symmetric slice domain; on such domains the two definitions coincide~\cite{GhiloniPerotti2011, GSS2013}.
\end{proof}

\begin{example}[Failure of compactness off $\Omega^\flat$]\label{ex:nonaxial}
Write $J = J_1 i + J_2 j + J_3 k \in \SSS$ and $f_n(x + yJ) = \sin(n J_1)$ for $y > 0$. Then $f_n \in C^\infty(\HH \setminus \RR)$ is constant along every slice $\CC_J \setminus \RR$, so $f_n \in \SRGS(\HH \setminus \RR)$, and $\norm{f_n} \leq 1$.
\begin{enumerate}[label=(\alph*),leftmargin=*]
\item Let $\Omega = B(p, \eps)$ with $p = x_0 + y_0 j$, $0 < \eps < y_0$ (not axially symmetric; $\Omega^\flat = \emptyset$). For small $\eta > 0$ the compact arc $\gamma = \{x_0 + y_0 (t i + \sqrt{1 - t^2} j) \st \abs{t} \leq \eta\}$ lies in $\Omega$, and $f_n\restr{\gamma} = \sin(nt)$. No subsequence $(\sin(n_k t))$ is Cauchy in sup norm on $[-\eta, \eta]$: fix $k$ and let $l \to \infty$; by the Riemann--Lebesgue lemma $\int_{-\eta}^{\eta} \sin(n_k t) \sin(n_l t)\, dt \to 0$, and $\int_{-\eta}^{\eta} \sin^2(n t)\, dt = \eta - \frac{\sin(2n\eta)}{2n}$, so
\[
\liminf_{l \to \infty} \norm{\sin n_k t - \sin n_l t}_{L^2(-\eta, \eta)}^2 \geq 2\eta - \tfrac{1}{n_k},
\]
and hence $\sup_{[-\eta,\eta]} \abs{\sin n_k t - \sin n_l t}^2 \geq \frac{1}{2\eta}\norm{\cdot}_{L^2}^2$ stays bounded below by a positive constant for $k$ large and suitable $l > k$. Thus $\{f_n\}$ is locally uniformly bounded but not normal: Montel's theorem fails on non-axially symmetric domains for the class $\SRGS$.
\item For $n \geq 1$, $f_n \notin \SR(\HH \setminus \RR)$. Suppose $f_n = \cI(F)$ and fix $z = x + iy$ with $y > 0$. Since $f_n(x - yJ) = f_n(x + y(-J)) = \sin(-nJ_1) = -\sin(nJ_1)$, formula~\eqref{eq:F1F2} gives, for every $J \in \SSS$,
\[
F_2(z) = -\tfrac{1}{2} J \bigl(f_n(x + yJ) - f_n(x - yJ)\bigr) = -J \sin(nJ_1).
\]
The left-hand side does not depend on $J$. For $J = j$ (so $J_1 = 0$) the right-hand side is $0$. For $J = t\,i + \sqrt{1 - t^2}\, j$ with $t = \tfrac{1}{2n} \in (0, 1)$ it is $-J \sin(\tfrac{1}{2}) \neq 0$. This contradiction shows $f_n \notin \SR(\HH \setminus \RR)$. Hence $\SRGS(\Omega) \supsetneq \SR(\Omega)$ for axially symmetric $\Omega$ without real points; compactness holds for the stem class $\SR$ (Theorem~\ref{thm:montel}) but not for $\SRGS$.
\end{enumerate}
\end{example}

\begin{table}[h]
\centering
\caption{Summary of the scope of the main theorems.}
\label{tab:scope}
\small
\renewcommand{\arraystretch}{1.3}
\begin{tabular}{@{}p{4.4cm}p{4.2cm}p{5.4cm}@{}}
\toprule
\textbf{Result} & \textbf{Axially symmetric $\Omega$ ($\SR$)} & \textbf{General open $\Omega$ ($\SRGS$)} \\
\midrule
Representation Formula (Prop.~\ref{prop:rep}) & global & only on $\Omega^\flat_\RR$ \\
Montel (Thm.~\ref{thm:montel}) & global on $\Omega$ & $\Omega^\flat_\RR$ only; fails in general (Ex.~\ref{ex:nonaxial}) \\
Vitali, Osgood (\S\ref{sec:vitali}--\S\ref{sec:osgood}) & global (symmetric slice domains) & on components of $\Omega^\flat_\RR$ \\
Hurwitz, Rouch\'e (\S\ref{sec:zeros}) & axially symmetric $\Lambda \Subset \Omega$ & axially symmetric $\Lambda \Subset \Omega^\flat_\RR$ \\
Dominated convergence & on $\Omega \setminus \RR$ & on $\Omega^\flat_\RR \setminus \RR$ \\
Montel, Vitali on fans (\S\ref{sec:nonaxial}) & two slices suffice & fans over paths from $\RR$ \\
\bottomrule
\end{tabular}
\end{table}

\begin{remark}[Why Example~\ref{ex:nonaxial}(a) fails: no slice-connectedness]\label{rem:whyfail}
In the \emph{slice topology} of~\cite{DRS2021, DRS2023}, whose open sets are the $\Omega \subset \HH$ with $\Omega \cap \CC_I$ open in $\CC_I$ for all $I \in \SSS$ (``slice-open'' sets; this topology is strictly finer than the Euclidean one), the set $\HH \setminus \RR = \bigsqcup_{J \in \SSS} \CC_J^+$, $\CC_J^+ = \{x + yJ \st y > 0\}$, is a disjoint union of slice-open sets. Hence the ball $B(p,\eps) \subset \HH \setminus \RR$ of Example~\ref{ex:nonaxial}(a) is the disjoint union of the slice-open pieces $B(p,\eps) \cap \CC_J^+$, it is not slice-connected, and the class $\SRsl(B(p,\eps)) = \prod_J \cO(B(p,\eps) \cap \CC_J^+; \HH)$ of \emph{slice-wise} holomorphic functions (the notion used in~\cite{DRS2023}; see below) has no relation between different slices. The subclass $\SRGS(B(p,\eps)) \subset \SRsl(B(p,\eps))$ of $C^1$ functions is smaller, but it still contains the smooth functions of Example~\ref{ex:nonaxial}(a). Likewise Example~\ref{ex:nonaxial}(b) is a variant of~\cite[Remark~7.5]{DRS2023}. Compactness can only be expected where slices are \emph{linked through the real axis}; this is made precise by the path formalism of~\cite{DRS2023}, which we now use.
\end{remark}

\subsection*{Paths, fans and Montel's theorem beyond $\Omega^\flat$}

Let $\Omega \subset \HH$ be slice-open and let $\SRsl(\Omega)$ be the set of $f \colon \Omega \to \HH$ whose restriction to $\Omega \cap \CC_I$ is holomorphic (left $I$-holomorphic, with continuous partial derivatives) for every $I \in \SSS$; this is the class called slice regular in~\cite{DRS2023}, and $\SRGS(\Omega) \subset \SRsl(\Omega)$ when $\Omega$ is Euclidean open. For $I \in \SSS$ put $\cP_I \colon \CC \to \CC_I$, $\cP_I(x + iy) = x + yI$. A \emph{path} is a continuous $\gamma \colon [0,1] \to \CC$ with $\gamma(0) \in \RR$; write $\gamma^I = \cP_I \circ \gamma$ and $\SSS(\Omega,\gamma) = \{I \in \SSS \st \gamma^I([0,1]) \subset \Omega\}$. We use the following fundamental result.

\begin{theorem}[Dou--Ren--Sabadini {\cite[Thm.~2.11]{DRS2023}}]\label{thm:DRS}
Let $\Omega$ be slice-open, $f \in \SRsl(\Omega)$, $\gamma$ a path, and $I, J, K \in \SSS$ with $J \neq K$ and $\gamma^I, \gamma^J, \gamma^K \subset \Omega$. Then
\[
f \circ \gamma^I = (I - K)(J - K)^{-1}\, f \circ \gamma^J + (I - J)(K - J)^{-1}\, f \circ \gamma^K .
\]
\end{theorem}

For axially symmetric $\Omega$ meeting $\RR$ this is the classical Representation Formula; in general it replaces it. Note that a path must start on the real axis inside $\Omega$, so $\SSS(\Omega,\gamma) = \emptyset$ for all paths when $\Omega \cap \RR = \emptyset$.

\begin{definition}[Fan]\label{def:fan}
Let $\gamma$ be a path with endpoint $z_0 = \gamma(1)$, $r > 0$, and $\Lambda \subset \SSS(\Omega,\gamma)$ with $\# \Lambda \geq 2$ such that $B_L(\cP_L(z_0), r) \subset \Omega \cap \CC_L$ for every $L \in \Lambda$ ($B_L(p,r)$ the open disc in $\CC_L$). The \emph{fan} is $\operatorname{Fan}(\gamma, r, \Lambda) = \{\cP_L(w) \st L \in \Lambda,\ \abs{w - z_0} < r\} \subset \Omega$.
\end{definition}

\begin{lemma}[Two slices control the whole fan]\label{lem:twoslices}
In the situation of Definition~\ref{def:fan}, let $J \neq K$ in $\Lambda$ and $f \in \SRsl(\Omega)$. For $L \in \Lambda$ and $\abs{w - z_0} < r$,
\begin{align*}
f(\cP_L w) &= (L - K)(J - K)^{-1} f(\cP_J w) + (L - J)(K - J)^{-1} f(\cP_K w), \\
\norm{f(\cP_L w)} &\leq \tfrac{2}{\abs{J - K}} \bigl(\norm{f(\cP_J w)} + \norm{f(\cP_K w)}\bigr).
\end{align*}
\end{lemma}
\begin{proof}
Let $\gamma_w$ be $\gamma$ followed by the segment $[z_0, w]$; it is a path, and for $M \in \Lambda$ we have $\gamma_w^M \subset \gamma^M \cup B_M(\cP_M(z_0), r) \subset \Omega$, because $\abs{\cP_M(u) - \cP_M(z_0)} = \abs{u - z_0}$. Apply Theorem~\ref{thm:DRS} to $\gamma_w$, the triple $(L, J, K)$, and evaluate at $t = 1$. The estimate follows from $\abs{L - K}, \abs{L - J} \leq 2$ and multiplicativity of the norm.
\end{proof}

\begin{theorem}[Montel's theorem on fans]\label{thm:montelfan}
Let $\operatorname{Fan}(\gamma,r,\Lambda)$ be as above, $J \neq K$ in $\Lambda$, and $\cF \subset \SRsl(\Omega)$ such that
\[
m := \sup_{f \in \cF}\ \sup_{\abs{w - z_0} < r} \bigl( \norm{f(\cP_J w)} + \norm{f(\cP_K w)} \bigr) < \infty .
\]
Then every sequence in $\cF$ has a subsequence $(f_{n_k})$ converging uniformly on $\{\cP_L(w) \st L \in \Lambda,\ \abs{w - z_0} \leq \rho\}$ for every $\rho < r$, and each limit function is holomorphic on every slice disc $B_L(\cP_L(z_0), r)$, $L \in \Lambda$.
\end{theorem}
\begin{proof}
The functions $g_n(w) = f_n(\cP_J w)$ and $h_n(w) = f_n(\cP_K w)$ are $\HH \cong \CC^2$-valued holomorphic functions on the disc $\{\abs{w - z_0} < r\} \subset \CC$ (after the splitting lemma), bounded by $m$. By the classical Montel theorem there is a subsequence along which $g_n$ and $h_n$ converge locally uniformly. By Lemma~\ref{lem:twoslices},
\[
\norm{f_n(\cP_L w) - f_k(\cP_L w)} \leq \tfrac{2}{\abs{J - K}} \bigl( \norm{g_n(w) - g_k(w)} + \norm{h_n(w) - h_k(w)} \bigr)
\]
with a constant independent of $L \in \Lambda$, so the subsequence is uniformly Cauchy on the stated sets. On each slice $\CC_L$ the limit is a locally uniform limit of left $L$-holomorphic functions, hence holomorphic.
\end{proof}

\begin{corollary}[Vitali on real fans]\label{cor:vitalifan}
Assume in addition that $B(z_0, r) \cap \RR \neq \emptyset$, and that for some $L_0 \in \Lambda$ the sequence $(f_n) \subset \cF$ converges pointwise on a set $E \subset B_{L_0}(\cP_{L_0}(z_0), r)$ having an accumulation point in that disc. Then $(f_n)$ converges uniformly on every set $\{\cP_L(w) \st L \in \Lambda,\ \abs{w - z_0} \leq \rho\}$, $\rho < r$.
\end{corollary}
\begin{proof}
By Lemma~\ref{lem:twoslices}, $(f_n \circ \cP_{L_0})$ is bounded on the disc, so by the classical Vitali theorem it converges locally uniformly there. The real interval $B(z_0,r) \cap \RR$ lies in every slice disc and $f_n$ converges on it; applying Vitali on the discs of $\CC_J$ and $\CC_K$ (bounded by hypothesis) with $E$ this interval gives convergence there, and Lemma~\ref{lem:twoslices} transfers it to all $L \in \Lambda$ uniformly. Locally uniform convergence follows as in Theorem~\ref{thm:montelfan}.
\end{proof}

\begin{example}[Slice-open sets that are not Euclidean-open]\label{ex:rho}
Let $x_0 \in \RR$, $\varrho \colon \SSS \to (0,\infty)$ with $\varrho(-L) = \varrho(L)$ and $\inf \varrho = 0$ (so $\varrho$ is necessarily discontinuous; e.g.\ $\varrho(\pm I) = 1$ and $\varrho(L) = \min\{1, \operatorname{dist}(L, \{\pm I\})\}$ otherwise), and $\Omega_\varrho = \bigcup_{L \in \SSS} \cP_L\bigl(D(x_0, \varrho(L))\bigr)$ (cf.\ the ellipses of~\cite[Ex.~3.2]{DRS2023}). It is slice-open, not axially symmetric, and not a Euclidean neighbourhood of $x_0$ because $\inf \varrho = 0$; if $\varrho$ had a positive minimum, $\Omega_\varrho$ would contain the ball $B(x_0, \min \varrho)$. For $0 < r < \sup \varrho$ the set $\Lambda_r = \{L \st \varrho(L) \geq r\}$ is infinite, the constant path $\gamma \equiv x_0$ gives $\Lambda_r \subset \SSS(\Omega_\varrho, \gamma)$, and Theorem~\ref{thm:montelfan} and Corollary~\ref{cor:vitalifan} apply on $\operatorname{Fan}(\gamma, r, \Lambda_r) = \bigcup_{L \in \Lambda_r} \cP_L(D(x_0, r))$ for families bounded on only \emph{two} slices.
\end{example}

\begin{remark}[Comparison with the axially symmetric case]\label{rem:fancompare}
If $\Omega$ is axially symmetric, $z_0 \in \Omega \cap \RR$ and $\Lambda = \SSS$, Theorem~\ref{thm:montelfan} is Theorem~\ref{thm:montel} with the (known) improvement that boundedness on two slices suffices. In general the equicontinuity \emph{in the slice parameter} $L$, which for axially symmetric sets comes from compactness of $\SSS$ and the stem function, is supplied by Theorem~\ref{thm:DRS}. Fans are not Euclidean neighbourhoods, so Theorem~\ref{thm:montelfan} is a statement in the slice topology. No Identity Principle is claimed on fans without a real point: if $B(z_0,r) \cap \RR = \emptyset$ and $\Lambda = \{J,K\}$, the fan is a disjoint union of two discs, and functions on the two discs are related only through the path $\gamma$ in $\Omega$. The identity principle on slice-connected sets is~\cite[Thm.~2.10]{DRS2023}; a $*$-product on such domains, preserving slice regularity, is constructed in~\cite{DJRY2024}.
\end{remark}

\section{Complement: dynamics of slice preserving maps}\label{sec:dynamics}

This short section records what the transfer principle gives for iteration; it is independent of the omitted-value results. For $A \subset \CC$ put $\hull(A) = \{x + yJ \st x + iy \in A,\, J \in \SSS\}$. The real-coefficient polynomial case was studied in~\cite{BDM2020}.

\begin{lemma}[Dimension of hulls]\label{lem:dimhull}
Let $A \subset \CC$ be conjugation symmetric and $A' = A \cap \{y > 0\}$. If $A' = \emptyset$ then $\hull(A) = A \subset \RR$; otherwise $\dimH \hull(A) = \dimH A' + 2$.
\end{lemma}
\begin{proof}
$\Phi \st \{y > 0\} \times \SSS \to \HH \setminus \RR$, $(x + iy, J) \mapsto x + yJ$ is a diffeomorphism, locally bi-Lipschitz, so $\dimH \Phi(A' \times \SSS) = \dimH A' + 2$ by the product formula~\cite[Ch.\ 7]{Falconer2003}; and $\dimH(A \cap \RR) \leq 1$.
\end{proof}

Let $U \subset \HH$ be open and axially symmetric, $f \in \SRs(U)$ with $f(U) \subset U$, and $g = f_I \st \unf{U} \to \unf{U}$ (independent of $I$ by Prop.~\ref{prop:sliceI}(b)); then $f^n(x + yJ) = g^n(x + iy)$ read in $\CC_J$. Define $\cF(f)$ as the set of $q \in U$ having an open neighbourhood on which $\{f^n\}$ is normal in the extended sense, $\cJ(f) = U \setminus \cF(f)$, and $\cF(g), \cJ(g)$ likewise.

\begin{proposition}[Transfer of Fatou and Julia sets]\label{prop:fatoujulia}
$\cF(f) = \hull \cF(g)$ and $\cJ(f) = \hull \cJ(g)$. The components of $\cF(f)$ are the sets $\hull(W)$, $W$ a component of $\cF(g)$.
\end{proposition}
\begin{proof}
If $\{f^n\}$ is normal on a ball around $q = x + yJ$, its restriction to $\CC_J$ shows $x + iy \in \cF(g)$. Conversely, if $\{g^n\}$ is normal on a disc $D \ni z$, it is normal on $D \cup \conj{D}$ because $g^n(\conj{z}) = \conj{g^n(z)}$, and the proof of Theorem~\ref{thm:transfer} gives normality of $\{f^n\}$ on the axially symmetric set $\hull(D)$. The statement on components holds because $\hull$ is the continuous image of $W \times \SSS$.
\end{proof}

\begin{theorem}[Polynomials with real coefficients]\label{thm:dynamics}
Let $g$ be a real polynomial of degree $d \geq 2$ and $f$ its slice regular extension. Then the filled Julia set is $\cK(f) = \hull \cK(g)$, and $\cJ(f) = \hull \cJ(g) = \del \cK(f)$ is compact, perfect and completely invariant. Moreover $\dimH \cJ(f) = \dimH(\cJ(g) \cap \{y > 0\}) + 2$ if $\cJ(g) \not\subset \RR$.
\end{theorem}
\begin{proof}
$\norm{f^n(x + yJ)} = \abs{g^n(x + iy)}$ gives $\cK(f) = \hull \cK(g)$. The remaining hull statements follow from Proposition~\ref{prop:fatoujulia}, the symmetry of $\cJ(g)$ and perfectness of $\cJ(g)$; the dimension formula is Lemma~\ref{lem:dimhull}.
\end{proof}

\begin{remark}
By Proposition~\ref{prop:fatoujulia} and the classical theory, periodic Fatou components of $f$ are hulls of periodic components of $g$, hence attracting or parabolic basins or Siegel discs, and repelling periodic points are dense in $\cJ(f)$.
\end{remark}

\noindent\textbf{The quaternionic Mandelbrot set.}
For $c \in \HH$ let $f_c(q) = q^2 + c$ and $\cM_\HH = \{c \in \HH \st (f_c^n(0)) \text{ bounded}\}$.

\begin{theorem}[Structure of $\cM_\HH$]\label{thm:mandelbrot}
Let $\cM \subset \CC$ be the Mandelbrot set and $\cM^+ = \cM \cap \{y \geq 0\}$. Then $\cM_\HH = \hull(\cM)$ is compact and $\cM_\HH \cap \CC_I = \cM$ for every $I$. The map $\pi \st \cM^+ \times \SSS \to \cM_\HH$, $\pi(z, I) = \Ree z + \Imm z \cdot I$, is a continuous surjection, injective on $\{\Imm z > 0\} \times \SSS$, and collapses $\{x\} \times \SSS$ to the point $x$ for each $x \in \cM \cap \RR$. Hence $\cM_\HH \cong (\cM^+ \times \SSS)/\!\sim$ is obtained by collapsing the sphere over each real point.
\end{theorem}
\begin{proof}
Every $c \in \HH$ lies in some $\CC_I$, which is a field invariant under $f_c$; so the orbit of $0$ is the classical one for $z^2 + c$, and $c \in \cM_\HH \iff c \in \cM$ (via $x + yI \leftrightarrow x + iy$). As $\cM$ is conjugation symmetric, $\cM_\HH = \hull(\cM)$. If $\pi(z,I) = \pi(z',I')$ with $\Imm z, \Imm z' > 0$, comparing real and imaginary parts and norms gives $z = z'$ and $I = I'$; for $\Imm z = 0$, $\pi(x, I) = x$. Since $\cM^+ \times \SSS$ is compact and $\cM_\HH$ Hausdorff, $\pi$ is a quotient map. For non-real $c$, $f_c$ is not slice preserving and $\cK_c$ need not be axially symmetric (Problem~\ref{prob:mandelbrot}).
\end{proof}

\section{Open problems}\label{sec:open}

\begin{problem}[Montel-type criterion for omitted values]\label{prob:picard}
Let $\Omega$ be a symmetric slice domain and $\cF \subset \SR(\Omega)$ a family such that every $f \in \cF$ omits the same four affinely independent values $a_0, \dots, a_3 \in \HH$. Is $\cF$ normal in the extended sense? (Theorem~\ref{thm:montelslice} treats only the case $\cF \subset \SRI(\Omega)$, where two omitted values on $\CC_I$ suffice.)

By Proposition~\ref{prop:omittednec}, an affirmative answer would contain the four-point Picard theorem~\cite{RZ2026}; moreover four is the least possible number of omitted values, and affine independence cannot be dropped. By contrast, the case where the omitted set has non-empty interior, or separates $\HH$, is settled by Theorem~\ref{thm:ball} and Corollary~\ref{cor:separating}, and a bound at one point does not simplify the problem (it would still imply~\cite{RZ2026}). The proof in~\cite{RZ2026} is global (Hadamard factorization and a second main theorem for entire curves in semi-abelian varieties) and relies on the real symmetry $F(\conj{z}) = F(z)^*$ of the stem function. The classical route to Montel-type theorems, Zalcman--Brody rescaling, produces limit curves $g \st \CC \to \CC^4$ centred at non-real points, for which this symmetry is lost, and which may in addition lie in the boundary quadrics $\{w \in \CC^4 \st \sum_m (w_m - a_{k,m})^2 = 0\}$. We therefore do not know whether the problem can be reduced to~\cite{RZ2026}.
\end{problem}

\begin{remark}[Constraining the values on $\RR$]\label{rem:realtrace}
A natural restriction is to impose $f(\Omega \cap \RR) \subset V$ for a real subspace $V \subset \HH$. If $V = \CC_J$ nothing new arises: for a symmetric slice domain, $f(\Omega \cap \RR) \subset \CC_J$ implies $f(\Omega \cap \CC_J) \subset \CC_J$ (write $f\restr{\CC_J} = \phi + \psi K$ with $K \perp J$ and $\phi, \psi$ scalar holomorphic; $\psi$ vanishes on a real interval, hence identically), so $f \in \SR_J(\Omega)$ and Theorem~\ref{thm:transfer} applies. The first genuinely new case is $\dim V = 3$. Then the stem function takes values in $\CC \otimes V \cong \CC^3$ and omitting $a \in \HH$ means that $G = F$ avoids the complex quadric $\{w \in \CC^3 \st N_3(w - a_V) + \rho^2 = 0\}$, where $\rho = \operatorname{dist}(a, V)$ and $N_3$ is the sum of three squares. These quadrics share the same conic at infinity, so they are not in general position and the classical hyperbolicity theorems for complements of hypersurfaces in general position do not apply directly. We did not pursue this case.
\end{remark}

\begin{problem}[Omitted sets of intermediate size]\label{prob:intermediate}
Let $E \subset \HH$ be a compact set contained in a real affine hyperplane and with non-empty interior relative to it (for instance a closed $3$-dimensional ball), so that $\HH \setminus E$ is connected. Is every family in $\SR(\Omega)$ omitting $E$ normal in the extended sense? Sets contained in a real $2$-plane do not suffice (Proposition~\ref{prop:omittednec}), while closed sets separating $\HH$ do (Corollary~\ref{cor:separating}).
\end{problem}

\begin{problem}[Exceptional sets]\label{prob:exceptional}
Which closed nowhere dense conjugation-symmetric sets $A \subset \CC$ occur as $\unf{\Omega} \setminus V$ in Theorem~\ref{thm:osgood}? Is $\dimH(\Omega \setminus U) = \dimH(A \setminus \RR) + 2$ ever sharper than the planar bound?
\end{problem}

\begin{problem}[$L^1$ near the real axis]\label{prob:L1nearR}
Does Theorem~\ref{thm:L1dom} extend to $\Omega \cap \RR$ under $g \in L^1_{\Loc}(\Omega)$? (See Remark~\ref{rem:weight}.)
\end{problem}

\begin{problem}[Slice-univalent functions]\label{prob:schlicht}
Find optimal classes of slice-injective functions (injective on every slice) that are locally bounded, extending Theorem~\ref{thm:schlicht} beyond $\SRI$.
\end{problem}

\begin{problem}[Non-axially symmetric domains]\label{prob:nonaxial}
Globalize Theorem~\ref{thm:montelfan}: for which slice-connected sets $\Omega$ is a family of slice regular functions bounded on two slices (uniformly along paths) normal on all of $\Omega$ in the slice topology? Prove Osgood-type, Hurwitz and Rouch\'e theorems there. For Hurwitz one would use the $*$-product of~\cite{DJRY2024} to define a substitute for $\nu_f$.
\end{problem}

\begin{problem}[Dynamics of $f_c$, $c \in \HH \setminus \RR$]\label{prob:mandelbrot}
Determine the structure of $\cK_c$ and of Fatou components for non-slice-preserving $f_c$, and whether Sullivan's non-wandering theorem has a quaternionic analogue beyond $\SRs$.
\end{problem}

\begin{problem}[Other algebras]\label{prob:algebras}
Which statements survive for slice regular functions on real alternative $*$-algebras (Remark~\ref{rem:otheralgebras}), e.g.\ for the octonions, where the norm comparison and the zero function $\nu_f$ must be re-examined?
\end{problem}


\end{document}